\documentclass[12pt,reqno]{amsart}
\usepackage{amsmath,amssymb,amsthm,amsfonts,mathtools,xcolor}
\usepackage[shortlabels]{enumitem}
\usepackage{shuffle}
\usepackage[abbrev]{amsrefs}
\usepackage[OT2,T1]{fontenc}
\usepackage[marginparwidth=0pt,margin=24truemm]{geometry}

\definecolor{mylinkcolor}{RGB}{16,156,81}
\definecolor{mycitecolor}{RGB}{20,80,140}

\usepackage{hyperref}
\usepackage{aliascnt}
\usepackage[nameinlink]{cleveref}
\hypersetup{
  setpagesize=false,
  bookmarksnumbered=true,
  bookmarksopen=true,
  colorlinks=true,
  linkcolor=mylinkcolor,
  citecolor=mycitecolor,
  urlcolor=mycitecolor
}

\crefformat{equation}{#2(#1)#3}
\Crefformat{equation}{#2(#1)#3}
\crefmultiformat{equation}{#2(#1)#3}{ and #2(#1)#3}{, #2(#1)#3}{ and #2(#1)#3}
\numberwithin{equation}{section}
\allowdisplaybreaks[2]
\everymath{\displaystyle}

\theoremstyle{definition}
\newtheorem{dfn}{Definition}[section]
\crefname{dfn}{Definition}{Definitions}

\theoremstyle{plain}
\newtheorem{mainthm}{Theorem}

\crefname{mainthm}{Theorem}{Theorems}
\newaliascnt{mainconj}{mainthm}

\aliascntresetthe{mainconj}
\crefname{mainconj}{Conjecture}{Conjectures}
\newaliascnt{thm}{dfn}
\newtheorem{thm}[thm]{Theorem}
\aliascntresetthe{thm}
\crefname{thm}{Theorem}{Theorems}
\newaliascnt{prop}{dfn}
\newtheorem{prop}[prop]{Proposition}
\aliascntresetthe{prop}
\crefname{prop}{Proposition}{Propositions}
\newaliascnt{conj}{dfn}
\newtheorem{conj}[conj]{Conjecture}
\aliascntresetthe{conj}
\crefname{conj}{Conjecture}{Conjectures}
\newaliascnt{cor}{dfn}
\newtheorem{cor}[cor]{Corollary}
\aliascntresetthe{cor}
\crefname{cor}{Corollary}{Corollaries}
\newaliascnt{lem}{dfn}
\newtheorem{lem}[lem]{Lemma}
\aliascntresetthe{lem}
\crefname{lem}{Lemma}{Lemmas}

\theoremstyle{remark}
\newaliascnt{remark}{dfn}
\newtheorem{remark}[remark]{Remark}
\aliascntresetthe{remark}
\crefname{remark}{Remark}{Remarks}

\theoremstyle{definition}
\newaliascnt{example}{dfn}
\newtheorem{example}[example]{Example}
\aliascntresetthe{example}
\crefname{example}{Example}{Examples}

\newcommand{\QQ}{\mathbb Q}
\newcommand{\ZZ}{\mathbb Z}
\newcommand{\HH}{\mathbb H}
\newcommand{\QB}{\QQ\langle\mathcal B\rangle}
\newcommand{\fmes}{\mathcal G^{\!f}}
\newcommand{\fmeshat}{\overline{\mathcal G}^{\!f}}
\newcommand{\ames}{\mathcal E}
\newcommand{\fames}{\mathcal E^{\!f}}
\newcommand{\fameshat}{\overline{\mathcal E}^{\!f}}
\newcommand{\gf}{G^{\!f}}
\newcommand{\gfh}{\overline{G}^{\!f}}
\newcommand{\genA}{\mathfrak A}
\newcommand{\genB}{\mathfrak B}
\newcommand{\tgenA}{\widetilde{\genA}}
\newcommand{\tgenB}{\widetilde{\genB}}
\newcommand{\bi}[2]{\genfrac{(}{)}{0pt}{}{#1}{#2}}

\newcommand{\sharpY}{{\#Y}}
\newcommand{\swapop}{\operatorname{swap}}
\newcommand{\muop}{\operatorname{mu}}
\newcommand{\invmu}{\operatorname{invmu}}
\newcommand{\gaxit}{\operatorname{gaxit}}
\newcommand{\gaxi}{\operatorname{gaxi}}
\newcommand{\ganit}{\operatorname{ganit}}
\newcommand{\garit}{\operatorname{garit}}
\newcommand{\gari}{\operatorname{gari}}
\newcommand{\invgari}{\operatorname{invgari}}

\newcommand{\adgari}{\operatorname{adgari}}
\newcommand{\ari}{\operatorname{ari}}
\newcommand{\uri}{\operatorname{uri}}
\newcommand{\pic}{\operatorname{pic}}
\newcommand{\poc}{\operatorname{poc}}
\newcommand{\picy}{\operatorname{picy}}
\newcommand{\cP}{\mathcal P}
\newcommand{\antiop}{\operatorname{anti}}
\newcommand{\negop}{\operatorname{neg}}
\newcommand{\asna}{\operatorname{asna}}
\newcommand{\crash}{\operatorname{crash}}
\newcommand{\ess}{\mathfrak{ess}}
\newcommand{\dess}{\mathfrak{\ddot e ss}}
\newcommand{\one}{\mathbf 1}

\newcommand{\bgari}{\operatorname{GBARI}}
\newcommand{\bgaripow}{\operatorname{GBARI}^{\operatorname{pow}}}

\newcommand{\bgariloc}{\operatorname{GBARI}^{\operatorname{loc}}}
\newcommand{\baripol}{\operatorname{BARI}^{\operatorname{pol}}}
\newcommand{\baripow}{\operatorname{BARI}^{\operatorname{pow}}}
\newcommand{\guri}{\operatorname{guri}}
\newcommand{\QBpos}{\QB^0_{\operatorname{pos}}}
\newcommand{\QBtwo}{\QB^0_{\geq2}}
\newcommand{\id}{\operatorname{id}}
\newcommand{\preuri}{\operatorname{preuri}}
\newcommand{\preari}{\operatorname{preari}}

\title[A coproduct for multiple Eisenstein series]
{A coproduct for multiple Eisenstein series}

\author{Henrik Bachmann}
\address{Graduate School of Mathematics, Nagoya University, Nagoya, Japan.}
\email{henrik.bachmann@math.nagoya-u.ac.jp}

\author{Annika Burmester}
\address{Faculty of Mathematics, Bielefeld University, Bielefeld, Germany.}
\email{aburmester@math.uni-bielefeld.de}

\date{\today}

\begin{document}

\begin{abstract}
Multiple Eisenstein series connect modular forms and multiple zeta values, with classical Eisenstein series in depth one and multiple zeta values as their Fourier constant terms. For the motivic coaction given by Goncharov's formula, Brown's criterion identifies the coinvariants in each positive even weight \(2m\) as the rational multiples of \(\zeta^{\mathfrak m}(2m)\). We construct a coproduct on formal multiple Eisenstein series modulo the ideal generated by \(\gf(2), \gf(4), \gf(6)\) and a coaction on the full formal algebra. The formal quasimodular forms take the place of the even motivic zeta values as the coinvariants of this coaction, and we characterize them as the common kernel of the induced derivations. We expect this construction to give a coaction on the algebra of classical multiple Eisenstein series.
\end{abstract}

\maketitle

\section{Introduction}

Multiple Eisenstein series were introduced by Gangl, Kaneko and Zagier in \cite{GKZ}. For \(k_1\geq3\), \(k_2,\ldots,k_r\geq2\) and \(\tau\) in the upper half-plane \(\HH\), they are defined by
\begin{equation}\label{eq:mes-def}
 G_{k_1,\ldots,k_r}(\tau)
 =\sum_{\substack{\lambda_1\succ\cdots\succ\lambda_r\succ0\\
 \lambda_i\in\ZZ\tau+\ZZ}}
 \frac{1}{\lambda_1^{k_1}\cdots\lambda_r^{k_r}},
\end{equation}
where \(m_1\tau+n_1\succ m_2\tau+n_2\) if \(m_1>m_2\), or if \(m_1=m_2\) and \(n_1>n_2\). Eisenstein summation extends the definition to \(k_1=2\). In depth one, the series of even weight are the classical Eisenstein series. The harmonic product makes the \(\QQ\)-span \(\ames\) of all multiple Eisenstein series an algebra. It contains the algebra of quasimodular forms \(\QQ[G_2,G_4,G_6]\).

The constant term of a multiple Eisenstein series is a multiple zeta value. More precisely, its Fourier expansion is
\begin{equation}\label{eq:fourier}
 G_{k_1,\ldots,k_r}(\tau)
 =\zeta(k_1,\ldots,k_r)+\sum_{n\geq1}a_nq^n
 \qquad(q=e^{2\pi i\tau}),
\end{equation}
where the coefficients $a_n$ belong to \(\mathcal Z[2\pi i]\) and \(\mathcal Z\) is the \(\QQ\)-algebra of multiple zeta values
\[
 \zeta(k_1,\ldots,k_r)=\sum_{m_1>\cdots>m_r>0}\frac{1}{m_1^{k_1}\cdots m_r^{k_r}}\qquad(k_1\geq2,\ k_2,\ldots,k_r\geq1).
\]
This raises the question of which structures on multiple zeta values extend to multiple Eisenstein series. Goncharov gave a coproduct formula for iterated integrals \cite{G}. In the motivic setting his formula gives a coproduct modulo \(\zeta^{\mathfrak m}(2)\) and Brown's coaction on the full algebra \cite{Br}. In this paper we construct the corresponding coproduct and coaction for formal multiple Eisenstein series. The formal quasimodular forms take the place of the polynomial algebra generated by \(\zeta^{\mathfrak m}(2)\).

Gangl, Kaneko and Zagier computed the Fourier expansion \cref{eq:fourier} in depth two \cite{GKZ}. A formula in arbitrary depth was given in \cite{Ba2}. The first author and Tasaka recovered it from Goncharov's coproduct for all \(k_i\geq2\) \cite{BT}. They evaluate the first factor by shuffle-regularized multiple zeta values and the second by the linear map given by multiple divisor sums \cite{BK1}, then multiply the values. For the algebra of multiple divisor sums \cite{BK1} with all indices at least two, the associated graded algebra for the weight filtration is isomorphic to \(\ames\) \cite{BKan}.

In \cite{BB} we constructed combinatorial multiple Eisenstein series with two rows of indices from a rational solution of the extended double shuffle equations and multiple divisor sums. For indices \(k_i\geq2\) we expected the convolution of the corresponding coefficient maps to give the combinatorial multiple Eisenstein series. This led us to ask whether the construction come from a coproduct in the two sets of indices \cite{BB}*{Remark~6.28}. A related question for \(q\)-analogues of multiple zeta values was raised in \cite{BK2}. Here we construct a coproduct on the formal word algebra. On words with positive indices its formula has the same shape as Goncharov's coproduct.

We use the balanced setup of \cite{Bu2} to describe the algebra of formal multiple Eisenstein series \cite{BIM,Bu3}. Let \(\QB\) be the space of words in the letters \(b_0,b_1,b_2,\ldots\) over \(\QQ\), with the empty word denoted by \(1\). On this space we define the quasi-shuffle product \(*\) by
\begin{equation}\label{eq:product}
 b_i u*b_jv
 =b_i(u*b_jv)+b_j(b_i u*v)
  +\mathbf 1_{i,j>0}\,b_{i+j}(u*v),
 \qquad 1*w=w*1=w.
\end{equation}
Here the last summand occurs only if both \(i\) and \(j\) are positive. Write \(\QB^0\) for the subalgebra spanned by \(1\) and the words \(w=b_{k_1}b_0^{m_1}\cdots b_{k_r}b_0^{m_r}\), where \(k_i\geq1\) and \(m_i\geq0\). Such a word has depth \(r\) and weight \(k_1+m_1+\cdots+k_r+m_r\). The involution \(\tau\) fixes \(1\) and is given by
\begin{equation}\label{eq:tau}
 \tau(w)=b_{m_r+1}b_0^{k_r-1}\cdots b_{m_1+1}b_0^{k_1-1}.
\end{equation}
Let \(I_\tau\) be the \(*\)-ideal generated by the differences \(w-\tau(w)\), and \(I_{\mathrm{ev}}\) the \(*\)-ideal generated by the depth-one words of even weight. The algebra of formal multiple Eisenstein series is
\begin{equation}\label{eq:fmes}
 \fmes:=(\QB^0,*)\big/I_\tau.
\end{equation}
We write \(\gf(k_1,0^{m_1},\ldots,k_r,0^{m_r})\) for the class of \(w\), where \(0^m\) denotes a string of \(m\) zeros. The formal quasimodular forms constitute the subalgebra \(\QQ[\gf(2),\gf(4),\gf(6)]\). We take the quotient by the ideal generated by these three elements,
\begin{equation}\label{eq:quotient}
 \fmeshat:=\fmes\big/(\gf(2),\gf(4),\gf(6)).
\end{equation}
By the argument in \cite{Bu1}*{proof of Proposition~4.25}, this ideal is the image of \(I_{\mathrm{ev}}\). Thus
\begin{equation}\label{eq:word-quotient}
 \fmeshat=(\QB^0,*)\big/(I_\tau+I_{\mathrm{ev}}).
\end{equation}
In this quotient the class of \(w\) is denoted by \(\gfh(k_1,0^{m_1},\ldots,k_r,0^{m_r})\).

The coproduct \(\Delta\) on \(\QB^0\) is given by \cref{eq:coproduct} below. For example, in depth two we have
\[
 \Delta(b_3b_3)=b_3b_3\otimes1+b_3\otimes b_3+1\otimes b_3b_3.
\]

\begin{mainthm}\label{thm:A}
\begin{enumerate}[label=(\roman*)]
\item The tuple \(\bigl(\QB^0,*,\Delta\bigr)\) is a connected graded Hopf algebra.
\item The ideal \(I_\tau+I_{\mathrm{ev}}\) is a Hopf ideal for \(\bigl(\QB^0,*,\Delta\bigr)\). Thus, \(\fmeshat\) is a connected graded Hopf~algebra.
\end{enumerate}
\end{mainthm}

Reading the first factor of the coproduct in \(\fmeshat\) and the second in \(\fmes\) gives a coaction on the full algebra.

\begin{mainthm}\label{thm:coaction}
\begin{enumerate}[label=(\roman*)]
\item The coproduct $\Delta$ induces a graded algebra coaction
\[
 \rho:\fmes\longrightarrow\fmeshat\otimes\fmes.
\]
\item We have \(\rho(f)=1\otimes f\) if and only if \(f \in \QQ[\gf(2),\gf(4),\gf(6)]\).
\item There is a noncanonical isomorphism of graded algebras
\begin{equation}\label{eq:splitting}
\fmes\cong\QQ[\gf(2),\gf(4),\gf(6)]\otimes\fmeshat.
\end{equation}
\end{enumerate}
\end{mainthm}

As in the motivic case \cite{Br}*{Section~3}, we can test for coinvariance using the indecomposables. Let \(\fmeshat_+\) be the ideal of elements of positive weight and put \(\mathfrak L=\fmeshat_+/(\fmeshat_+)^2\). For \(n\geq1\), the projection onto its weight-\(n\) part
\begin{equation}\label{eq:pi_n}
 \pi_n:\fmeshat\longrightarrow\mathfrak L_n
\end{equation}
gives a derivation
\begin{equation}\label{eq:coaction-derivations}
 \partial_n=(\pi_n\otimes\operatorname{id})\circ\rho:
 \fmes\longrightarrow\mathfrak L_n\otimes\fmes.
\end{equation}

\begin{mainthm}\label{thm:quasimodular-kernel}
We have
\[
 \QQ[\gf(2),\gf(4),\gf(6)]
 =\bigcap_{n\geq1}\ker\partial_n.
\]
\end{mainthm}
The algebra of quasimodular forms is an example of an \(\mathfrak{sl}_2\)-algebra. In \cite{BIM} it was shown that the  \(\mathfrak{sl}_2\)-action of quasimodular forms can be extended to the whole algebra $\fmes$. We will show in Section \ref{sec:sl2} that the coproduct and coaction behave well under this action.

Let \(\fames\subseteq\fmes\) be the span of \(1\) and the series \(\gf(k_1,\ldots,k_r)\) with all \(k_i\geq2\). Its image \(\fameshat\subseteq\fmeshat\) is spanned by \(1\) and the corresponding classes \(\gfh(k_1,\ldots,k_r)\). By the bi-multiple Eisenstein series construction of \cite{BKM}, sending \(\gf(k_1,\ldots,k_r)\) to \(G_{k_1,\ldots,k_r}\) gives a surjective algebra homomorphism from \(\fames\) to \(\ames\). The \(\mathfrak{sl}_2\)-action of \cite{BIM} preserves \(\fames\) \cite{BKM} and induces an action on \(\ames\) through this map \cite{BKan}. With these actions the map is expected to be an isomorphism of \(\mathfrak{sl}_2\)-algebras, cf.\ \cite{BIM}. Its injectivity remains open. For the classical multiple Eisenstein series of Gangl, Kaneko and Zagier defined in \cref{eq:mes-def}, we therefore expect the following result to give a Hopf algebra structure on \(\ames/(G_2,G_4,G_6)\).

\begin{mainthm}\label{thm:classicalcoproduct}
The algebra $\fameshat$ is a graded Hopf subalgebra of $\fmeshat$. In particular,
\[
\Delta(\fameshat)\subseteq\fameshat\otimes\fameshat.
\]
\end{mainthm}

The words \(b_{k_1}\cdots b_{k_r}\) with all \(k_i\geq1\) span a Hopf subalgebra of \(\QB^0\) by Proposition \ref{prop:nozeros} and it is conjectured to be all of \(\fmeshat\) \cite{Ba1}.

We now give the explicit formula for \(\Delta\) in balanced words. For \(r\geq1\), collect the words of depth \(r\) in the generating series
\[
 \genB_r\bi{X_1,\ldots,X_r}{Y_1,\ldots,Y_r}
 =\sum_{\substack{k_i\geq1\\m_i\geq0}}b_{k_1}b_0^{m_1}\cdots b_{k_r}b_0^{m_r}\prod_{i=1}^r X_i^{k_i-1}Y_i^{m_i}.
\]
We define a variant of \(\genB\) in all depths by \cref{eq:tilde-balanced,eq:tilde-recursion} and denote it by \(\tgenB\). The first two components are
\[
 \tgenB_0=1,\qquad \tgenB_1\bi{X_1}{Y_1}=-\genB_1\bi{X_1}{Y_1}
\]
and in depth two it is given by
\begin{align*}
 \tgenB\bi{X_1,X_2}{Y_1,Y_2}
 =&-\genB\bi{X_2,X_1}{Y_2-Y_1,Y_2}+\genB\bi{X_1}{Y_1}\genB\bi{X_2}{Y_2-Y_1}\\
 &+\frac{\genB\bi{X_1-X_2}{Y_1}-\genB\bi{X_1}{Y_1}}{X_2}
 +\frac{\genB\bi{X_2}{Y_2-Y_1}-\genB\bi{X_2-X_1}{Y_2-Y_1}}{X_1}.
\end{align*}

Put \(X_a^b=X_a-X_b\), \(Y_a^b=Y_a-Y_b\) and \(Y_0=0\), then
\begin{equation}\label{eq:coproduct}
 \Delta\,\genB_r\bi{X_1,\ldots,X_r}{Y_1,\ldots,Y_r}
 =\sum_{\substack{0\leq j\leq r\\
 0=r_0<n_1\leq r_1<\cdots<n_j\leq r_j\leq r}}
 P_{\boldsymbol n,\boldsymbol r}\bi{X_1,\ldots,X_r}{Y_1,\ldots,Y_r}
 \otimes
 \genB_j\bi{X_{n_1},\ldots,X_{n_j}}{Y_{r_1},\ldots,Y_{r_j}},
\end{equation}
where
\begin{align}\label{eq:leftfactor}
 P_{\boldsymbol n,\boldsymbol r}\bi{X_1,\ldots,X_r}{Y_1,\ldots,Y_r}
 ={}&\prod_{i=1}^{j}
 \genB_{n_i-r_{i-1}-1}\bi{X_{r_{i-1}+1}^{n_i},\ldots,X_{n_i-1}^{n_i}}
     {Y_{r_{i-1}+1}^{r_{i-1}},\ldots,Y_{n_i-1}^{r_{i-1}}}\,
 \tgenB_{r_i-n_i}\bi{X_{r_i}^{n_i},\ldots,X_{n_i+1}^{n_i}}
     {Y_{r_i}^{r_i-1},\ldots,Y_{r_i}^{n_i}}\notag\\
 &\cdot
 \genB_{r-r_j}\bi{X_{r_j+1},\ldots,X_r}{Y_{r_j+1}^{r_j},\ldots,Y_r^{r_j}}.
\end{align}
Products in \cref{eq:leftfactor} use the quasi-shuffle product on coefficients. 

In Section \ref{sec:bimoulds_guri} we study the guri product of bimoulds, using the swap identities proved in the appendix. The proof of Theorem \ref{thm:A} in Section \ref{sec:coproduct} identifies convolution of characters with the guri product in reverse order. From the proof of part (ii) we also recover the closure under the uri bracket of swap-invariant alternil power-series bimoulds with even depth-one component \cite{BKa}. In \cite{BuK} the second author and K\"uhn obtained a coproduct from a conjectural post-Lie structure for the uri bracket and asked for a closed formula. We identify the graded dual of \(\fmeshat\) with the universal enveloping algebra of the uri Lie algebra, or equivalently of the balanced double shuffle Lie algebra of \cite{Bu1,BKa}. Together with the splitting in Theorem \ref{thm:coaction}, this proves the decomposition conjectured by the second author \cite{Bu1}.

We prove Theorem \ref{thm:coaction} and \ref{thm:quasimodular-kernel} in Section \ref{subsec:coaction} and Theorem \ref{thm:classicalcoproduct} in Section \ref{sec:nozeros}. In Section \ref{sec:mes-relations} we use the reduced coproduct in depth two to relate formal multiple Eisenstein series to period polynomials. Finally, Section \ref{sec:sl2} shows that \(D,W\) and the corrected lowering operator \(\overline\delta\) act on \(\fmeshat\) by Hopf derivations and that the coaction respects this \(\mathfrak{sl}_2\)-action on the first factor and the action of \cite{BIM} on the second.

\section*{Acknowledgments}
This project was partially supported by JSPS KAKENHI Grant 26K22254.  The second author is funded by the Klaus Tschira Boost Fund and by the Deutsche Forschungsgemeinschaft (DFG, German Research Foundation) –
Project-ID 491392403 – TRR 358.

\section*{AI declaration}
This project began about two years ago. The authors developed the main structure of the coproduct formula from the question in \cite{BB}*{Remark~6.28}. They guessed the formula for \(\tgenB\) in small depths, and ChatGPT Astra found the construction in arbitrary depth. In developing the proofs of the main theorems, the authors worked in dialogue with current AI models. The authors wrote and checked the paper and take full responsibility for its results.

\section{Bimoulds and the guri product} \label{sec:bimoulds_guri} 

This section develops the bimould theory needed to construct a coproduct on \(\fmeshat\) in later chapters. Throughout this section, \(R\) denotes a commutative, unital \(\QQ\)-algebra.  A \emph{bimould} over \(R\) is a family \(A=(A_r)_{r\geq0}\) with \(A_0\in R\) and
\[
A_r\in
 R[[X_1,\ldots,X_r,Y_1,\ldots,Y_r]]
 \qquad(r\geq1).
\]
It is called \emph{normalized} if \(A_0=1\) and we denote the space of normalized power-series bimoulds by $\bgaripow$.

Let \(\mathcal L_r(R)\) denote the localization of \(R[[X_1,\ldots,X_r,Y_1,\ldots,Y_r]]\) at the multiplicative set generated by the \(X_i\) and the \(X_i-X_j\) with \(i\neq j\). The power series ring embeds into \(\mathcal L_r(R)\), and identities between power series or polynomials may be verified there.  By a \emph{localized bimould} over \(R\) we mean a family \(M=(M_r)_{r\geq0}\) with \(M_0\in R\) and \(M_r\in\mathcal L_r(R)\). We denote the space of normalized localized bimoulds by $\bgariloc$.

In the following, we write the depth-\(n\) component of a bimould \(M\) as \(M(w_1\cdots w_n)\), using the biletters 
\[w_i=\binom{X_i}{Y_i}.\]
The product of two bimoulds \(A,B\) is defined by
\begin{equation}\label{eq:mu}
 \muop(A,B)(w_1\cdots w_r)
 =\sum_{i=0}^{r}A(w_1\cdots w_i)\,B(w_{i+1}\cdots w_r),
\end{equation}
with unit \(\one=(1,0,0,\ldots)\), and \(\invmu(A)\) denotes the \(\muop\)-inverse of a normalized bimould $A$.

\subsection{guri product}  For normalized bimoulds \(B,C\), the operator \(\gaxit_{B,C}\) is defined on bimoulds \(M\) by \(\gaxit_{B,C}(M)_0=M_0\) and, for \(n\geq1\),
\begin{equation}\label{eq:gaxit}
 \gaxit_{B,C}(M)(w_1\cdots w_n)
 =\sum_{s\geq1}
 \sum_{\substack{0=q_0<p_1\leq q_1<p_2\leq q_2\\
 <\cdots<p_s\leq q_s=n}}
 M\bigl(\widehat w_{p_1}\cdots\widehat w_{p_s}\bigr)
 \prod_{i=1}^{s}
 B_{[q_{i-1}+1,\,p_i-1]}^{(X_{p_i})}\,
 C_{[p_i+1,\,q_i]}^{(X_{p_i})},
\end{equation}
where 
\begin{equation}\label{eq:block}
 \widehat w_{p_i} =\bi{X_{p_i}}{Y_{q_{i-1}+1}+\cdots+Y_{q_i}},\qquad A_{[p,q]}^{(t)}
 = A_{q-p+1}
 \bi{X_p-t,\ldots,X_q-t}{Y_p,\ldots,Y_q},
 \quad A_{[p,p-1]}^{(t)}=1.
\end{equation}
Under the identification \((u_i,v_i)=(Y_i,X_i)\), formula \cref{eq:gaxit} is exactly the standard \(\gaxit\) operation, and for normalized bimoulds \(B,C\) it agrees with the normalizations of \cite{Ec2} and \cite{Kaw1}.  We use the following standard properties from \cite{Ec2}, \cite{Kaw1}.  The operator \(\gaxit_{B,C}\) is an algebra morphism for \(\muop\),
\begin{equation}\label{eq:gaxit-mult}
 \gaxit_{B,C}\bigl(\muop(M,N)\bigr)
 =\muop\bigl(\gaxit_{B,C}(M),\gaxit_{B,C}(N)\bigr),
\end{equation}
and the composition of two such operators is again of the same form,
\begin{equation}\label{eq:gaxit-comp}
\begin{gathered}
 \gaxit_{B,C}\circ\gaxit_{A,D}
 =\gaxit_{\gaxi((A,D),(B,C))},\\
 \gaxi\bigl((A,D),(B,C)\bigr)
 :=\bigl(\muop(\gaxit_{B,C}(A),B),
        \muop(C,\gaxit_{B,C}(D))\bigr).
\end{gathered}
\end{equation}
The product \(\gaxi\) is associative and makes the pairs of normalized bimoulds into the \emph{GAXI group}.  Since all of these identities are finite sums in each fixed depth, they hold over every commutative, unital \(\QQ\)-algebra $R$ and also for localized bimoulds. Set $\garit_B=\gaxit_{B,\invmu(B)}$ and 
\begin{equation} \label{eq:def_gari}
\gari(A,B)=\muop(\garit_B(A),B).
\end{equation}
Recall \'{E}calle's special localized bimoulds, given by \(\pic_0=\poc_0=1\) and, for \(r\geq1\),
\begin{equation}\label{eq:pic-poc}
 \pic(w_1\cdots w_r)=\frac1{X_1\cdots X_r},
 \qquad
 \poc(w_1\cdots w_r)
 =
 -\frac1{X_1(X_1-X_2)\cdots(X_{r-1}-X_r)}.
\end{equation}
Set \(\ganit_C=\gaxit_{\one,C}\). The maps $\ganit_{\pic}$ and $\ganit_{\poc}$ are inverse to each other, 
\begin{align} \label{eq:ganit_pic/poc_inverse}
\ganit_{\pic}\circ \ganit_{\poc}=\ganit_{\poc}\circ\ganit_{\pic}=\operatorname{id}.
\end{align}

\begin{dfn}
For two normalized bimoulds $A,B$, we define the \emph{guri product} as
\[
\guri(A,B)=\ganit_{\pic}\Big(\gari\Big(\ganit_{\poc}(A),\ganit_{\poc}(B)\Big)\Big).
\]
\end{dfn}

We denote by \(\bgaripow_{is}\) resp. \(\bgariloc_{is}\) the space of symmetril bimoulds inside \(\bgaripow\) resp. \(\bgariloc\). For a precise definition of symmetrility we refer to \cite[§2.3]{Sc}.

\begin{prop} \label{prop:guri_ass_symmetril}
The guri product on $\bgariloc_{is}$ is associative with unit $\one$.
\end{prop}

\begin{proof}
By \cite{Ko}*{Theorem~3.24}, $\ganit_{\pic}$ is a bijection from the set of symmetral bimoulds to the set of symmetril bimoulds with inverse given by $\ganit_{\poc}$. The gari product preserves symmetral bimoulds by \cite{Kaw1}*{Proposition~3.17}, so the guri product preserves symmetril bimoulds. Its associativity follows from \cite{Kaw1}*{Corollary~3.15}. Since $\one$ is the unit for the gari product and $\ganit_{\poc}(\one)=\one$, it is also the unit for the guri product.
\end{proof}

\subsection{Compatibility with swap and power series} For a bimould \(A\), set \(\swapop(A)_0=A_0\), and for \(r\geq1\) define
\begin{equation}\label{eq:swap}
 \swapop(A)_r
 \bi{X_1,\ldots,X_r}{Y_1,\ldots,Y_r}
 = A_r
 \bi{Y_1+\cdots+Y_r,Y_1+\cdots+Y_{r-1},\ldots,Y_1}
 {X_r,X_{r-1}-X_r,\ldots,X_1-X_2}.
\end{equation}
Set
\begin{equation}\label{eq:SM0}
\bgaripow_{\underline{is},swap}
 :=
 \left\{
 A\in \bgaripow_{is}\ \middle|\
 \swapop(A)=A,\quad
 A_1\bi{-X_1}{-Y_1}=A_1\bi{X_1}{Y_1}
 \right\}.
\end{equation}
The goal of this section is to show the following.
\begin{thm} \label{thm:guri_group}
\begin{enumerate}[(i)] 
\item The pair \((\bgaripow_{\underline{is},swap}, \guri)\) is a group.
\item If $A\in\bgaripow$ is symmetril and swap invariant and $B\in\bgaripow_{\underline{is},swap}$, then also $\guri(A,B)$ is symmetril and swap invariant.
\end{enumerate}
\end{thm}

By Proposition \ref{prop:guri_ass_symmetril}, the guri product preserves symmetril bimoulds. It remains to show that it preserves power-series bimoulds and is compatible with swap.

\begin{lem}\label{lem:conjugation}
\begin{enumerate}[label=(\roman*)]
\item For \(A\in\bgariloc\), we have
\begin{equation}\label{eq:conjugation}
 \ganit_{\pic}\circ\garit_{\ganit_{\poc}(A)}\circ \ganit_{\poc}
 =
 \gaxit_{A,\widetilde{A}},
\end{equation}
where \(\widetilde{A}=\muop\Bigl(
 \pic,\invmu(A),
 \ganit_{\pic}\bigl(\garit_{\ganit_{\poc}(A)}(\poc)\bigr)\Bigr). \)
\item For $A\in\bgaripow$, we have $\widetilde A\in\bgaripow$.
\end{enumerate}
\end{lem}

\begin{proof}
(i) is a straight-forward application of \cref{eq:gaxit-comp}.

For (ii), let \(V\) be the localized bimould concentrated in depth one with \(V(w_1)=1/X_1\), and put \(J=\one-V\). By \cref{eq:gaxit} and \cref{eq:pic-poc}, we have
\[
\ganit_{\poc}(J)(w_1\cdots w_r)=-\frac1{X_1}\poc_{[2,r]}^{(X_1)}=\poc(w_1\cdots w_r)\qquad(r\geq1).
\]
Together with (i), we get
\begin{align*}
\gaxit_{A,\widetilde{A}}(J)&=\ganit_{\pic}\bigl(\garit_{\ganit_{\poc}(A)}(\ganit_{\poc}(J))\bigr) \\
&=\ganit_{\pic}\bigl(\garit_{\ganit_{\poc}(A)}(\poc)\bigr)\\
&=\muop\bigl(A,\invmu(A),
 \ganit_{\pic}(\garit_{\ganit_{\poc}(A)}(\poc))\bigr) \\
&=\muop(A,J,\widetilde{A}),
\end{align*}
where the last equality uses \(\muop(J,\pic)=\one\), which follows from
\[
\begin{aligned}
\muop(J,\operatorname{pic})(w_1,\ldots,w_r)
&=\operatorname{pic}_r
-\frac1{X_1}\operatorname{pic}_{r-1}(w_2,\ldots,w_r)\\
&=\frac1{X_1\cdots X_r}
-\frac1{X_1}\frac1{X_2\cdots X_r}=0
\end{aligned}
\] 
for $r\geq1$.
Expanding the definitions, we obtain that $\gaxit_{A,\widetilde{A}}(J)=\muop(A,J,\widetilde{A})$ is equivalent to
\begin{align*}
-\sum_{i=1}^r \frac{1}{X_i}A_{[1,i-1]}^{(X_i)}\widetilde{A}_{[i+1,r]}^{(X_i)}=\sum_{i=0}^r A_{[1,i]}^{(0)}\widetilde{A}_{[i+1,r]}^{(0)}-\sum_{i=1}^r \frac{1}{X_i}A_{[1,i-1]}^{(0)}\widetilde{A}_{[i+1,r]}^{(0)}, \quad r\geq1,
\end{align*}
where we used the notation from \cref{eq:block}. Reordering yields a recursive formula for $\widetilde{A}$,
\begin{align} \label{eq:tilde-recursion}
\widetilde{A}_r=-\sum_{i=1}^r A_{[1,i]}^{(0)}\widetilde{A}_{[i+1,r]}^{(0)} + \sum_{i=1}^r \frac{1}{X_i} \Big(A_{[1,i-1]}^{(0)}\widetilde{A}_{[i+1,r]}^{(0)}-A_{[1,i-1]}^{(X_i)}\widetilde{A}_{[i+1,r]}^{(X_i)}\Big).
\end{align}
That the components of \(\widetilde{A}\) are power series follows now by induction on the depth: Every tilde component on the right of \cref{eq:tilde-recursion} has smaller depth, and hence is a power series. In particular, the whole first sum is a power series. For the second sum, observe that both \(A_{[1,i-1]}^{(0)}\widetilde{A}_{[i+1,r]}^{(0)}\) and \(A_{[1,i-1]}^{(X_i)}\widetilde{A}_{[i+1,r]}^{(X_i)}\) have the same constant term when considered as a power series in \(X_i\). Hence, their difference is divisible by \(X_i\), thus the whole second sum is also a power series.
\end{proof}

\begin{cor} \label{cor:guri_pol}
If \(A,B\in\bgaripow\), then \(\guri(A,B)\in\bgaripow\).
\end{cor}

\begin{proof}
By \cref{eq:gaxit-mult}, \(\ganit_{\pic}\) and \(\ganit_{\poc}\) preserve \(\muop\), so we have
\begin{align*}
\guri(A,B)&=\ganit_{\pic}\Big(\muop\Big(\garit_{\ganit_{\poc}(B)}(\ganit_{\poc}(A)),\ganit_{\poc}(B)\Big)\Big) \\
&= \muop\Big(\ganit_{\pic}\big(\garit_{\ganit_{\poc}(B)}(\ganit_{\poc}(A))\big),B\Big) \\
&\overset{\cref{eq:conjugation}}{=} \muop\big(\gaxit_{B,\widetilde{B}}(A),B\big).
\end{align*}
By Lemma \ref{lem:conjugation}\,(ii), we have \(\widetilde B\in\bgaripow\), and the operations \(\gaxit\) and \(\muop\) preserve power series bimoulds.
\end{proof}

Now we give the proof of Theorem \ref{thm:guri_group}. We will use several statements needed for the swap invariance, which will be proven in Appendix \ref{sec:appendix}.

\begin{proof}[Proof of Theorem \ref{thm:guri_group}]
Let \(A\in\bgaripow\) be symmetril and swap invariant, and let \(B\in\bgaripow_{\underline{is},swap}\). By Proposition \ref{prop:guri_ass_symmetril}, Corollary \ref{cor:guri_pol} and Corollary \ref{cor:guri-swap-invariant}, the product \(\guri(A,B)\) is symmetril and swap invariant and belongs to \(\bgaripow\). This proves (ii). 

For (i), let \(A,B\in\bgaripow_{\underline{is},swap}\). Since \(\guri(A,B)_1=A_1+B_1\), part (ii) also gives that \(\bgaripow_{\underline{is},swap}\) is closed under the guri product. Associativity and the unit follow from Proposition \ref{prop:guri_ass_symmetril}. By Lemma \ref{lem:guri_inverse}, the guri inverse of $A\in \bgaripow_{\underline{is},swap}$ is given by
\[
\operatorname{invguri}(A):=\ganit_{\pic}(\invgari(\ganit_{\poc}(A))) \in \bgariloc_{\underline{is},swap}.
\]
It remains to prove that \(\operatorname{invguri}(A)\) is a power-series bimould. From Lemma \ref{lem:conjugation}\,(i) we get
\[
\guri(A,\operatorname{invguri}(A))=\muop(\gaxit_{\operatorname{invguri}(A),\widetilde{\operatorname{invguri}(A)}}(A),\operatorname{invguri}(A)),
\]
which has depth-\(r\) terms \(A_r+\operatorname{invguri}(A)_r\) and terms involving only components of smaller depth. For \(r\geq1\), the equation \(\guri(A,\operatorname{invguri}(A))_r=0\) therefore expresses \(\operatorname{invguri}(A)_r\) in terms of components of lower depth. Together with \cref{eq:tilde-recursion}, this proves by induction on the depth that \(\operatorname{invguri}(A)_r\) is a power series. Hence, we get \(\operatorname{invguri}(A)\in\bgaripow_{\underline{is},swap}\).
\end{proof}

\section{A coproduct on formal multiple Eisenstein series}\label{sec:coproduct}

To give a coproduct on the algebra $\fmeshat$ introduced in \cref{eq:word-quotient}, we first connect formal multiple Eisenstein series to bimoulds.

The \emph{balanced bimould} is given by \(\genB_0=1\) and
\begin{equation}\label{eq:Bseries}
\genB\bi{X_1,\ldots,X_r}{Y_1,\ldots,Y_r}
=\sum_{\substack{k_i\geq1\\m_i\geq0}} b_{k_1}b_0^{m_1}\cdots b_{k_r}b_0^{m_r} \prod_{i=1}^rX_i^{k_i-1}Y_i^{m_i}.
\end{equation}
We define the bimould $\genA$ by
\begin{equation}\label{eq:sharpY}
 \genA\bi{X_1,\ldots,X_r}{Y_1,\ldots,Y_r}
 =\genB^{\sharpY}\bi{X_1,\ldots,X_r}{Y_1,\ldots,Y_r}
 =\genB\bi{X_1,\ldots,X_r}{Y_1,Y_1+Y_2,\ldots,Y_1+\cdots+Y_r}.
\end{equation}
Conversely,
\begin{equation}\label{eq:sharpY-inverse}
 \genB\bi{X_1,\ldots,X_r}{Y_1,\ldots,Y_r}
 =\genA\bi{X_1,\ldots,X_r}
 {Y_1,Y_2-Y_1,\ldots,Y_r-Y_{r-1}}.
\end{equation}
\begin{remark}
The bimould $\genA$ is the universal bimould in the bi setup of \cite{BIM} via the isomorphism given in \cite[Theorem 7.4]{Bu2}.
\end{remark}

Let \(R\) be a commutative, unital \(\QQ\)-algebra.  An \emph{\(R\)-character} is an algebra homomorphism \(\varphi\colon(\QB^0,*)\to R\).  Applying \(\varphi\) coefficient-wise to \(\genA\) gives a normalized bimould $\varphi(\genA)$ over R, precisely
\[
\varphi(\genA)=(\varphi(\genA)_r)_{r\geq0},\quad \varphi(\genA)_r\bi{X_1,\ldots,X_r}{Y_1,\ldots,Y_r}=\sum_{\substack{k_i\geq1 \\ m_i\geq0}} \varphi(b_{k_1}b_0^{m_1}\cdots b_{k_r}b_0^{m_r}) \prod_{i=1}^r X_i^{k_i-1} (Y_1+\cdots+Y_i)^{m_i}.
\]
As the transformation \cref{eq:sharpY} is invertible, \(\varphi\) is uniquely determined by \(\varphi(\genA)\).

A normalized bimould \(A\) over \(R\) is symmetril if and only if \(A=\varphi(\genA)\) for an \(R\)-character \(\varphi\) (see \cite{Ec2}, \cite{Bu1}*{Section~5}). 

Consider the \(R\)-character
\begin{align} \label{eq:pi}
\pi:(\QB^0,*)\to \fmeshat,\quad b_{k_1}b_0^{m_1}\cdots b_{k_r}b_0^{m_r}\mapsto \gfh(k_1,0^{m_1},\ldots,k_r,0^{m_r}).
\end{align}
By the previous observation $\pi(\genA)$ is symmetril, and as $\pi(\tau(w))=\pi(w)$ for all $w\in \QB^0$, $\pi(\genA)$ is also swap invariant (see \cite{Bu1}*{Section~5}). Finally, as $\pi(b_kb_0^m)=0$ for $k+m$ even, the depth $1$ component of $\pi(\genA)$ is even. Altogether, this shows
\begin{align} \label{eq:pi(A)_in_isswap}
\pi(\genA)\in \bgaripow_{\underline{is},swap}.
\end{align}
Therefore, the guri product from Theorem \ref{thm:guri_group} induces a coproduct on $\fmeshat$; we will prove this in the following. 

We start by defining the coproduct on the free algebra $(\QB^0,*)$. By Lemma \ref{lem:conjugation} (i), we have 
\begin{align*}
\guri(A,B)&=\ganit_{\pic}\big(\gari\big(\ganit_{\poc}(A),\ganit_{\poc}(B)\big)\big)\\
&=\muop\big(\ganit_{\pic}(\garit_{\ganit_{\poc}(B)}(\ganit_{\poc}(A))),B\big) \\
&=\muop\big(\gaxit_{B,\widetilde{B}}(A),B\big).
\end{align*}
Expanding this formula using the definition of $\muop$ and $\gaxit$ gives
\begin{align*}
\guri(A,B)\bi{X_1,\ldots,X_r}{Y_1,\ldots,Y_r}= \sum_{\substack{0\leq j\leq r\\
 0=r_0<n_1\leq r_1<\cdots<n_j\leq r_j\leq r}} \hspace{-0.7cm}
 Q_{\boldsymbol n,\boldsymbol r}^{B}\bi{X_1,\ldots,X_r}{Y_1,\ldots,Y_r}
 A\bi{X_{n_1},\ldots,X_{n_j}}
 {Y_{r_0+1:r_1},\ldots,
  Y_{r_{j-1}+1:r_j}},
\end{align*}
where with the notation from \cref{eq:block}
\begin{equation}\label{eq:leftfactor-A}
 Q_{\boldsymbol n,\boldsymbol r}^{B}\bi{X_1,\ldots,X_r}{Y_1,\ldots,Y_r}
 =
 \left(
 \prod_{i=1}^{j}
 B_{[r_{i-1}+1,n_i-1]}^{(X_{n_i})}\,
 \widetilde{B}_{[n_i+1,r_i]}^{(X_{n_i})}
 \right)
 B_{[r_j+1,r]}^{(0)}
\end{equation}
and \(Y_{p:q}=Y_p+\cdots+Y_q\). This determines the definition of the coproduct on $\QB^0$.
\begin{dfn} \label{def:coproduct}
Define the coproduct $\Delta:\QB^0\to \QB^0\otimes\QB^0$ coefficientwise by
\begin{equation*}
 \Delta(\genA)\bi{X_1,\ldots,X_r}{Y_1,\ldots,Y_r}
 =
 \sum_{\substack{0\leq j\leq r\\
 0=r_0<n_1\leq r_1<\cdots<n_j\leq r_j\leq r}} \hspace{-0.7cm}
 Q_{\boldsymbol n,\boldsymbol r}^{\genA}\bi{X_1,\ldots,X_r}{Y_1,\ldots,Y_r}
 \otimes
 \genA\bi{X_{n_1},\ldots,X_{n_j}}
 {Y_{r_0+1:r_1},\ldots,
  Y_{r_{j-1}+1:r_j}}.
\end{equation*}
\end{dfn}
  
Under the transformation from \cref{eq:sharpY}, the coproduct formula from Definition \ref{def:coproduct} directly translates into the coproduct formula \cref{eq:coproduct} from the introduction. Here we put $\tgenB_0=1$ and
\begin{equation}\label{eq:tilde-balanced}
\tgenB_r\bi{X_1,\ldots,X_r}{Y_1,\ldots,Y_r}
=\tgenA_r\bi{X_r,\ldots,X_1}{Y_r-Y_{r-1},\ldots,Y_2-Y_1,Y_1}.
\end{equation}

\begin{example} \label{ex:depth12}
We have
\begin{align*}
 \tgenA\bi{X_1}{Y_1}
 &=-\genA\bi{X_1}{Y_1}, \\
 \tgenA\bi{X_1,X_2}{Y_1,Y_2}
 &=-\genA\bi{X_1,X_2}{Y_1,Y_2}+\genA\bi{X_1}{Y_1}\genA\bi{X_2}{Y_2}
 +\frac{\genA\bi{X_2-X_1}{Y_2}
 -\genA\bi{X_2}{Y_2}}{X_1}
 +\frac{\genA\bi{X_1}{Y_1}
 -\genA\bi{X_1-X_2}{Y_1}}{X_2}.
\end{align*}
Thus, we get
\begin{equation}\label{eq:depth-one-prim}
 \Delta\,\genA\bi{X_1}{Y_1}
 =
 \genA\bi{X_1}{Y_1}\otimes1
 +1\otimes\genA\bi{X_1}{Y_1},
\end{equation}
and
\begin{align*}
\Delta\,\genA\bi{X_1,X_2}{Y_1,Y_2}
&=\genA\bi{X_1,X_2}{Y_1,Y_2}\otimes1
+1\otimes\genA\bi{X_1,X_2}{Y_1,Y_2}
+\genA_1\bi{X_2}{Y_2}\otimes\genA_1\bi{X_1}{Y_1}\\
&\hspace{0.4cm}-\genA_1\bi{X_2-X_1}{Y_2}\otimes\genA_1\bi{X_1}{Y_1+Y_2}
+\genA_1\bi{X_1-X_2}{Y_1}
\otimes\genA_1\bi{X_2}{Y_1+Y_2}.
\end{align*}
In \(\QB^0\), we deduce the following formulas
\begin{align}\begin{split}\label{eq:depth-two-coeff}
\Delta(b_kb_0^m)&=b_kb_0^m\otimes 1+1\otimes b_kb_0^m, \\
\Delta(b_{k_1}b_0^{m_1}b_{k_2}b_0^{m_2})&= b_{k_1}b_0^{m_1}b_{k_2}b_0^{m_2}\otimes1+1\otimes b_{k_1}b_0^{m_1}b_{k_2}b_0^{m_2}\\
&\quad+\sum_{\substack{n_1+n_2=m_1+m_2 \\ n_1,n_2\geq0}}
(-1)^{m_2+n_2}\binom{n_2}{m_2}
b_{k_2}b_0^{n_2} \otimes b_{k_1}b_0^{n_1}\\
&\quad-\sum_{\substack{\ell_1+\ell_2=k_1+k_2 \\ n_1+n_2=m_1+m_2 \\ \ell_1,\ell_2\geq1, n_1,n_2\geq0}}
(-1)^{k_2+\ell_2+m_1}\binom{n_1}{m_1}\binom{\ell_2-1}{k_2-1}
b_{\ell_2}b_0^{n_1}\otimes b_{\ell_1}b_0^{n_2} \\
&\quad+\sum_{\substack{\ell_1+\ell_2=k_1+k_2\\ \ell_1,\ell_2\geq1}}
(-1)^{k_1+\ell_1}\binom{\ell_1-1}{k_1-1}
b_{\ell_1}b_0^{m_1}\otimes b_{\ell_2}b_0^{m_2},
\end{split}
\end{align}
where \(\binom{a}{b}=0\) when \(b<0\) or \(b>a\).
\end{example}

For \(R\)-characters \(\varphi,\psi\) their convolution is 
\[ \varphi\star\psi:=\mu_R\circ(\varphi\otimes\psi)\circ\Delta,
\]
where \(\mu_R\) denotes multiplication in \(R\). By construction, we have
\begin{equation}\label{eq:char-conv}
 (\varphi\star\psi)(\genA)
 =\guri(\psi(\genA),\varphi(\genA)).
\end{equation}

\subsection{Proof of Theorem \ref{thm:A} (i)} \label{subsec:proofA}

We prove that $(\QB^0,*,\Delta)$ is a graded connected Hopf algebra. First note that the two maps
\begin{equation} \label{eq:p1_p2}
p_1,p_2\colon\QB^0\to\QB^0\otimes\QB^0,\qquad p_1(u)=u\otimes1,\ 
p_2(u)= 1\otimes u,
\end{equation}
are \(R\)-characters for the commutative \(\QQ\)-algebra \(R=(\QB^0,*)\otimes(\QB^0,*)\), and that
\begin{equation}\label{eq:Delta-conv}
 p_1\star p_2=\Delta,
\end{equation}
since \((p_1\star p_2)(u)=\sum(u_{(1)}\otimes1)*(1\otimes u_{(2)}) =\sum u_{(1)}\otimes u_{(2)}\) for \(\Delta(u)=\sum u_{(1)}\otimes u_{(2)}\).  By \cref{eq:char-conv}, we have 
\begin{align} \label{eq:guri_p1_p2}
\Delta(\genA)=(p_1\star p_2)(\genA)=\guri(p_2(\genA),p_1(\genA)).
\end{align}
As $p_1,\ p_2$ are \(R\)-characters, \(p_1(\genA),\ p_2(\genA)\) are symmetril, and by Proposition \ref{prop:guri_ass_symmetril} also their guri product is symmetril.  Hence, by \cref{eq:guri_p1_p2} \(\Delta(\genA)\) is also symmetril, so \(\Delta\) is also an \(R\)-character. This means, \(\Delta\) is compatible with the algebra product \(*\). 

For the counit, let \(\varepsilon\colon\QB^0\to\QQ\) be the projection onto the coefficient of the empty word, and let \(e\colon\QB^0\to\QB^0\) be its composition with the unit map \(\QQ\to\QB^0\).  Then \(e\) and \(\operatorname{id}\) are \(\QB^0\)-characters with \(e(\genA)=\one\) and \(\operatorname{id}(\genA)=\genA\).  By \cref{eq:char-conv} and Proposition \ref{prop:guri_ass_symmetril}, we get
\[
(e\star\operatorname{id})(\genA)=\guri(\genA,\one)=\genA.
\] 
Thus, \(e\star\operatorname{id}= \operatorname{id}\), which is equivalent to \((\varepsilon\otimes\operatorname{id})\Delta=\operatorname{id}\). The identity \((\operatorname{id}\otimes\varepsilon)\Delta=\operatorname{id}\) follows in the same way, so \(\Delta\) is counital.

For coassociativity, consider the three embeddings 
\[ q_1,q_2,q_3\colon\QB^0\to(\QB^0)^{\otimes3}, \quad q_1(u)=u\otimes1\otimes1,\ q_2(u)=1\otimes u\otimes 1,\ q_3(u)=1\otimes 1\otimes u,
\] 
which are \(R\)-characters for \(R=(\QB^0)^{\otimes3}\).  As in \cref{eq:Delta-conv}, one computes
\begin{equation*}
(\Delta\otimes\operatorname{id})\Delta=(q_1\star q_2)\star q_3,
\qquad
(\operatorname{id}\otimes\Delta)\Delta=q_1\star(q_2\star q_3).
\end{equation*}
By Proposition \ref{prop:guri_ass_symmetril} the guri product is associative , therefore we have
\begin{align*}
((q_1\star q_2)\star q_3)(\genA)&=\guri\bigl(q_3(\genA),\guri(q_2(\genA),q_1(\genA))\bigr)\\
&=\guri\bigl(\guri(q_3(\genA),q_2(\genA)),q_1(\genA)\bigr)\\
&=(q_1\star(q_2\star q_3))(\genA).
\end{align*}
Hence the characters \((q_1\star q_2)\star q_3\) and \(q_1\star(q_2\star q_3)\) agree and we get the coassociativity:
\[(\Delta\otimes\operatorname{id})\Delta=(\operatorname{id}\otimes\Delta)\Delta.\]
By expanding the terms in Definition \ref{def:coproduct}, one checks that \(\Delta\) preserves the weight. Altogether, \((\QB^0,*,\Delta)\) is a weight-graded connected bialgebra, and hence a connected graded Hopf algebra.
\qed

\subsection{Proof of Theorem \ref{thm:A} (ii)} \label{subsec:proofA2} We prove that 
\[
I_\tau+I_{\mathrm{ev}}=(w-\tau(w)\mid w\in \QB^0)+(b_kb_0^m\mid k+m \text{ even})
\]
from \cref{eq:word-quotient} is a Hopf ideal for \((\QB^0,*,\Delta)\).

We first consider $I_{\mathrm{ev}}$. All depth-one words \(b_kb_0^m\) are primitive by Example \ref{ex:depth12}, so $I_{\mathrm{ev}}$ is generated by primitives.  For arbitrary \(u,v\in\QB^0\) and $k+m$ even, we get 
\[
\Delta(u*b_kb_0^m*v)=\Delta(u)*(b_kb_0^m\otimes1+1\otimes b_kb_0^m)*\Delta(v) \in I_{\mathrm{ev}}\otimes\QB^0+\QB^0\otimes I_{\mathrm{ev}}.
\]
Together with \(\varepsilon(I_{\mathrm{ev}})=0\), this shows that \(I_{\mathrm{ev}}\) is a biideal.  Since its generators are homogeneous, \(I_{\mathrm{ev}}\) is a Hopf ideal.

It remains to establish compatibility with the involution \(\tau\):
\begin{equation}\label{eq:descent-tau}
 \Delta(I_\tau)\subseteq
(I_\tau+I_{\mathrm{ev}})\otimes\QB^0
+\QB^0\otimes(I_\tau+I_{\mathrm{ev}}).
\end{equation}
Consider the projection $\pi:\QB^0\to \fmeshat$ from \cref{eq:pi}, and define the \((\fmeshat\otimes\fmeshat)\)-characters
\[
\overline{p}_i=(\pi\otimes \pi)\circ p_i,\qquad i=1,2,
\]
where the maps $p_i$ are defined in \cref{eq:p1_p2}. By definition of $\pi$, we have
\begin{align} \label{eq:overline(p)_prop}
\overline{p}_i(\tau(w))=\overline{p}_i(w),\qquad \overline{p}_i(b_kb_0^m)=0 \text{ for } k+m \text{ even.}
\end{align}
Thus similarly to \cref{eq:pi(A)_in_isswap}, we have $\overline{p}_i(\genA)\in \bgaripow_{\underline{is},swap}$. By Theorem \ref{thm:guri_group}, we deduce that
\[
(\overline{p}_1\star \overline{p}_2)(\genA)=\guri(\overline{p}_2(\genA),\overline{p}_1(\genA)) \in \bgaripow_{\underline{is},swap}.
\]
Thus, also $\overline{p}_1\star \overline{p}_2=(\pi\otimes\pi)\Delta$ satisfies the conditions in \cref{eq:overline(p)_prop}. This means \((\pi\otimes\pi)\Delta(I_\tau+I_{\mathrm{ev}})=0\) proving \cref{eq:descent-tau}. The ideal \(I_\tau+I_{\mathrm{ev}}\) is weight homogeneous and contained in \(\ker\varepsilon\), so it is a Hopf ideal.
\qed

\subsection{The uri Lie algebra}\label{subsec:graded-dual}

We denote by \(\baripow\) the space of bimoulds \(A=(A_r)_{r\geq 0}\) satisfying \(A_0=0\) and whose components are power series. We derive a formula for the Lie bracket on \(\baripow\) from the guri product on \(\bgaripow.\) For $B\in \baripow$, define $\lambda(B)$ by
\[
\widetilde{\one+tB}=\one+t\lambda(B)\qquad(t^2=0).
\]
Using \cref{eq:tilde-recursion}, we explicitly get \(\lambda(B)_0=0\), \(\lambda(B)_1=-B_1\), and 
\begin{equation}\label{eq:lambda-recursion}
\lambda(B)_r=-B_r+
\frac{\lambda(B)_{[2,r]}^{(0)}-\lambda(B)_{[2,r]}^{(X_1)}}{X_1}
+\frac{B_{[1,r-1]}^{(0)}-B_{[1,r-1]}^{(X_r)}}{X_r}
\qquad(r\geq2).
\end{equation}
Note that as before each quotient is a polynomial. Next, we define for \(A,B\in \baripow\) the bimould \(\preuri(A,B)\in\baripow\)  by
\begin{equation}\label{eq:guri-preuri}
\guri(\one+sA,\one+tB)=\one+sA+tB+st\,\preuri(A,B)
\qquad(s^2=t^2=0).
\end{equation}
Using $\guri(A,B)=\muop(\gaxit_{B,\widetilde B}(A),B)$ from the proof of Corollary \ref{cor:guri_pol} and the definition of gaxit, this gives
\begin{align}\label{eq:preuri-lambda}
\preuri(A,B)_r\bi{X_1,\ldots,X_r}{Y_1,\ldots,Y_r}
&=\muop(A,B)_r\bi{X_1,\ldots,X_r}{Y_1,\ldots,Y_r}\notag\\
&\quad+\sum_{1\leq c<d\leq r}
A\bi{X_1,\ldots,X_{c-1},X_d,\ldots,X_r}{Y_1,\ldots,Y_{c-1},Y_{c:d},Y_{d+1},\ldots,Y_r}
B_{[c,d-1]}^{(X_d)}\\
&\quad+\sum_{1\leq c<d\leq r}
A\bi{X_1,\ldots,X_c,X_{d+1},\ldots,X_r}{Y_1,\ldots,Y_{c-1},Y_{c:d},Y_{d+1},\ldots,Y_r}
\lambda(B)_{[c+1,d]}^{(X_c)}.\notag
\end{align}
The right hand side of \cref{eq:preuri-lambda} also makes sense for any power series bimould \(A\) and \(B\in \baripow\), hence we extend the definition to this case. We get with the same calculation as before
\begin{equation}\label{eq:guri-infinitesimal}
\guri(A,\one+tB)=A+t\,\preuri(A,B)\qquad(t^2=0).
\end{equation}
The Lie bracket on \(\baripow\) is then given by
\begin{align} \label{eq:def_uri}
\uri(A,B)=\preuri(A,B)-\preuri(B,A).
\end{align}
It agrees with the uri bracket introduced by K\"uhn and Schneps (cf \cite{BKS}), in particular, we also have
\begin{align} \label{eq:preuri_and_preari}
\preuri(A,B)=\ganit_{\pic}\big(\preari(\ganit_{\poc}(A),\ganit_{\poc}(B))
\big)
\end{align}
where \(\preari\) is for example defined in \cite[equation (2.2.6)]{Sc}.

Denote by $\baripol_{\underline{il},swap}$ the space of polynomial alternil bimoulds \(A\in\baripow\) with only finitely many nonzero depths, which are swap invariant and whose depth \(1\) component \(A_1\) is even. Here, alternility means symmetrility modulo products, for a precise definition we refer to \cite[§2.3]{Sc}. Then, the bimoulds in \(\baripol_{\underline{il},swap}\) are exactly the polynomial bimoulds with finite depth support for which $\one+tA\in\bgaripow_{\underline{is},swap}$ over $\QQ[t]/(t^2)$.
Linearizing Theorem \ref{thm:guri_group} shows together with the discussion above that $(\operatorname{BARI}_{\underline{il},swap}^{\operatorname{pol}},\uri)$ is a Lie algebra. This recovers \cite[Theorem~A]{BKa}.

\begin{lem} \label{lem:Lie_iso_BARI_Prim}
We have a Lie algebra isomorphism 
\begin{align*}
\operatorname{BARI}_{\underline{il},swap}^{\operatorname{pol}}
&\longrightarrow\operatorname{Prim}((\fmeshat)^\vee),\\
A&\longmapsto-\ell_A,
\end{align*}
where $\ell_A:\fmeshat\to \QQ$ is defined by $\ell_A(\pi(\genA))=A$.
\end{lem}

\begin{proof}
As $\fmeshat$ is a Hopf algebra by Theorem \ref{thm:A}\,(ii), an element \(\ell\in(\fmeshat)^\vee\) is primitive if and only if
\[
\ell(x*y)=\varepsilon(x)\ell(y)+\ell(x)\varepsilon(y),
\]
where \(\varepsilon\) denotes the counit. This is equivalent to \(\varepsilon+t\ell:\fmeshat\to\QQ[t]/(t^2)\) being a character, as
\begin{align*}
(\varepsilon+t\ell)(x*y)&=\varepsilon(x)\varepsilon(y)+t\ell(x*y), \\
(\varepsilon+t\ell)(x)(\varepsilon+t\ell)(y)&=\varepsilon(x)\varepsilon(y)+t(\varepsilon(x)\ell(y)+\ell(x)\varepsilon(y)).
\end{align*}
Put \(A=\ell(\pi(\genA))\). This is a polynomial bimould with vanishing depth-zero component and only finitely many nonzero depths, as \(\ell(1)=0\) and \(\ell\) has finite weight support. As \(\varepsilon+t\ell\) is a character, we deduce that \(\one+tA\) is symmetril. Expanding the symmetrility conditions for \(\one+t A\), one obtains that \(A\) must be alternil. Similar to the discussion before \cref{eq:pi(A)_in_isswap} we have
\[
\swapop(A)=(\ell\circ\pi\circ\tau)(\genA)=(\ell\circ\pi)(\genA)=A.
\]
As \(\ell(\pi(b_kb_0^m))=0\) for \(k+m\) even, \(A_1\) is even. Altogether, this shows that \(A\in \operatorname{BARI}_{\underline{il},swap}^{\operatorname{pol}}\).

Conversely, consider \(A\in\operatorname{BARI}_{\underline{il},swap}^{\operatorname{pol}}\). We define the map \(\ell_A:\QB^0\to \QQ\) by \(\ell_A(1)=0\) and \(\ell_A(b_{k_1}b_0^{m_1}\cdots b_{k_r}b_0^{m_r})\) being the coefficient of \( X_1^{k_1-1}Y_1^{m_1}\cdots X_r^{k_r-1}Y_r^{m_r}\) in 
\[A_r\bi{X_1,\ldots,X_r}{Y_1,Y_2-Y_1,\ldots,Y_r-Y_{r-1}}.\]
As before, as \(A\) is alternil, \(\varepsilon+t\ell_A:\QB^0\to \QQ[t]/(t^2)\) is a character, and as \(A\) is swap invariant, we have \(\ell_A(w-\tau(w))=0\). Evenness of \(A_1\) gives \(\ell_A(b_kb_0^m)=0\) for even \(k+m\). Hence \(\ell_A\) vanishes on \(I_\tau+I_{\mathrm{ev}}\) and descends to a primitive functional on \(\fmeshat\). Polynomial components and finite depth support give finite weight support. Clearly, the two constructions are inverse to each other, therefore we have a vector space isomorphism
\[
\operatorname{BARI}_{\underline{il},swap}^{\operatorname{pol}}\to \operatorname{Prim}((\fmeshat)^\vee).
\]
Let \(A,B\in \operatorname{BARI}_{\underline{il},swap}^{\operatorname{pol}}\) and consider the characters \(\varepsilon+s\ell_A:\fmeshat\to \QQ[s]/(s^2)\) and \(\varepsilon+t\ell_B:\fmeshat\to \QQ[t]/(t^2)\). With \cref{eq:char-conv} we get (over $\QQ[s,t]/(s^2,t^2)$)
\begin{align*}
st\,[\ell_A,\ell_B](\pi(\genA))
&=\big((\varepsilon+s\ell_A)\star(\varepsilon+t\ell_B)\big)(\pi(\genA))
-\big((\varepsilon+t\ell_B)\star(\varepsilon+s\ell_A)\big)(\pi(\genA))\\
&=\guri(\one+tB,\one+sA)-\guri(\one+sA,\one+tB)\\
&=-st\,\uri(A,B),
\end{align*}
where the last equality uses \cref{eq:guri-preuri} and \cref{eq:def_uri}. We deduce \([\ell_A,\ell_B]=-\ell_{\uri(A,B)}\), hence \(A\mapsto-\ell_A\) is a Lie algebra isomorphism.
\end{proof}

By applying the Cartier-Quillen-Milnor-Moore theorem to the isomorphism in Lemma \ref{lem:Lie_iso_BARI_Prim} we get the following.

\begin{cor}\label{cor:enveloping}
There is an isomorphism of graded Hopf algebras
\[
 \fmeshat\cong U(\operatorname{BARI}_{\underline{il},swap}^{\operatorname{pol}})^\vee\,.
\]
In particular, \(\fmeshat\) is a polynomial algebra.
\end{cor}

By \cite{BKa}*{Theorem~B}, we have a Lie algebra isomorphism \((\mathfrak{bm}_0,\{\ ,\ \}_{\mathrm b})\simeq(\operatorname{BARI}_{\underline{il},swap}^{\operatorname{pol}},\uri)\), where the space \(\mathfrak{bm}_0\) and the bracket \(\{\ ,\ \}_{\mathrm b}\) are introduced in \cite{Bu1}. Thus Corollary \ref{cor:enveloping} also gives
\[
 \fmeshat\cong U(\mathfrak{bm}_0)^\vee.
\]
Together with Theorem \ref{thm:coaction}\,(iii), this proves the tensor product decomposition conjectured in \cite[Conjecture 4.26, Theorem 4.27]{Bu1}.

\section{The coaction and quasi-modularity}\label{subsec:coaction}

Decompose the projection \(\pi:\QB^0\to\fmeshat\) from \cref{eq:pi} into \(\pi=q\circ p\), where 
\begin{align} \label{eq:def_p_q}
p:\QB^0\to\fmes,\qquad q:\fmes\to\fmeshat.
\end{align}

\begin{dfn}
The coaction \(\rho:\fmes\rightarrow\fmeshat\otimes\fmes\) is defined by
\begin{equation}\label{eq:coaction}
\rho\circ p=(\pi\otimes p)\circ\Delta,
\end{equation}
where \(\Delta\) is the coproduct on \(\QB^0\).
\end{dfn}

\subsection{Proof of Theorem \ref{thm:coaction} (i)}
We prove that $\rho$ defines a graded algebra coaction. Consider the \((\fmeshat\otimes\fmes)\)-characters 
\[\widetilde{p}_1=(\pi\otimes p)\circ p_1,\quad \widetilde{p}_2=(\pi\otimes p)\circ p_2,\] where $p_1,\ p_2$ are defined in \cref{eq:p1_p2}. Similarly to Subsection \ref{subsec:proofA2}, we get that $\widetilde{p}_1(\genA)\in \bgaripow_{\underline{is},swap}$ and that $\widetilde{p}_2(\genA)\in \bgaripow$ is symmetril and swap invariant.  By Theorem \ref{thm:guri_group}, we get that
\[
(\widetilde{p}_1\star\widetilde{p}_2)(\genA)=\guri(\widetilde{p}_2(\genA),\widetilde{p}_1(\genA))
\]
is swap invariant. Thus, \(\widetilde{p}_1\star\widetilde{p}_2=(\pi\otimes p)\Delta\) vanishes on \(I_\tau\), which proves that \(\rho\) is well defined. It is a graded algebra map because \(\Delta\), \(\pi\) and \(p\) are graded algebra maps. Projecting the coassociativity and counit identities for \(\Delta\) gives
\[
(\Delta\otimes\operatorname{id})\rho
=(\operatorname{id}\otimes\rho)\rho,
\qquad
(\varepsilon\otimes\operatorname{id})\rho=\operatorname{id},
\]
so \(\rho\) is a coaction.
\qed

\begin{remark}
The order of the tensor factors matters in the definition of \(\rho\). For \(r=b_1b_1b_0-b_2b_1\in I_\tau\), the depth-two formula from Example \ref{ex:depth12} gives
\[
 \Delta(r)=r\otimes1+1\otimes r-2b_2\otimes b_1.
\]
Hence \((p\otimes\pi)\Delta(r)=-2\gf(2)\otimes\gfh(1)\ne0\), so we do not get a map \(\fmes\to\fmes\otimes\fmeshat\). 
\end{remark}

\subsection{Proof of Theorem \ref{thm:coaction} (ii), (iii)}\label{subsec:coaction-splitting}

We prove that \(\QQ[\gf(2),\gf(4),\gf(6)]\) is exactly the algebra of coinvariants in \(\fmes\) and that there is an isomorphism of graded algebras
\begin{equation*}
\fmes\cong\QQ[\gf(2),\gf(4),\gf(6)]\otimes\fmeshat.
\end{equation*} 
The first step is the following observation about graded comodule algebras.

\begin{lem}\label{lem:graded-hopf-slice}
Let \(H\) be a finitely generated, commutative, connected graded Hopf algebra over \(\QQ\), and \(A\) a commutative, connected graded algebra over \(\QQ\). Assume that there is a graded coaction \(\rho:A\to H\otimes A\), such that \(\rho(ab)=\rho(a)\rho(b)\), and a surjective graded algebra morphism \(p:A\to H\), such that \(\Delta\circ p=(\mathrm{id}\otimes p)\circ \rho\). Let \(C=\{a\in A\mid \rho(a)=1\otimes a\}\), then there is a graded algebra isomorphism
\[
 A\cong C\otimes H.
\]
Moreover, there is a graded algebra morphism \(r:A\to C\), such that \(r|_C=\operatorname{id}_C\). 
\end{lem}
\begin{proof}
Let \(\mathfrak g=\operatorname{Prim}(H^\vee)\), so \(H^\vee=U(\mathfrak g)\). The space \(\mathfrak g\) is dual to \(H_+/H_+^2\), where \(H_+=\ker\varepsilon\), and is therefore finite dimensional because \(H\) is finitely generated. Its degrees are positive. We argue by induction on \(\dim\mathfrak g\), starting with the trivial case \(\mathfrak g=0\). Otherwise, choose a nonzero \(v\in\mathfrak g_d\) of maximal degree. The positive grading makes \(v\) central in \(\mathfrak g\) and hence in \(U(\mathfrak g)\). Define
\[
D_A=(v\otimes\operatorname{id})\circ\rho,
\qquad 
D_H=(v\otimes\operatorname{id})\circ\Delta.
\]
Since \(v\) is primitive, \(D_A\) and \(D_H\) are derivations. Both lower the degree by \(d\), so they are locally nilpotent.
Choose \(h\in H_d\) with \(v(h)=1\), and choose \(x\in A_d\) with \(p(x)=h\). Then by construction \(D_H(h)=1\), and thus
\[
p(D_A(x))=(v\otimes \operatorname{id})(\operatorname{id}\otimes p)\rho(x)=(v\otimes \operatorname{id})\Delta(p(x))=D_H(h)=1.
\]
Since \(D_A(x)\in A_0=\QQ\), we deduce \(D_A(x)=1\). Define the Dixmier map
\[
\theta_A(a)=\sum_{n\geq0}\frac{(-x)^n}{n!}D_A^n(a).
\]
By the slice theorem (see \cite[Proposition~1.3.21 and Corollary~1.3.23]{Es}), \(\theta_A\) is an algebra morphism satisfying
\[
\theta_A(A)\subset \ker D_A,\qquad \theta_A|_{\ker D_A}=\operatorname{id},
\]
and, moreover, 
\[A=(\ker D_A)[x].\]  
Similarly, we get \(H=(\ker D_H)[h]\) with Dixmier map \(\theta_H\). Since \(p\) is an algebra map with \(p(x)=h\) and \(p\circ D_A=D_H\circ p\), we have 
\[
p\circ\theta_A=\theta_H\circ p.
\]
Hence \(p:\ker D_A\to\ker D_H\) is surjective: for \(b\in\ker D_H\) and \(a\in A\) with
\(p(a)=b\), we get \(p(\theta_A(a))=\theta_H(b)=b\). So \(\theta_A(a)\in \ker D_A\) is a preimage of \(b\) under \(p\).\\
Since \(D_H\) is by definition dual to left multiplication by \(v\)
\[
\ker D_H
=\bigl(U(\mathfrak g)/vU(\mathfrak g)\bigr)^\vee
=U(\mathfrak g/\QQ v)^\vee,
\]
where the second equality follows from the centrality of \(v\). Thus \(\ker D_H\) is a commutative, connected graded Hopf algebra, and its primitive graded dual has dimension \(\dim\mathfrak g-1\). It is finitely generated because \(\theta_H\) maps the finitely generated algebra \(H\) onto it. Coassociativity and centrality of \(v\) give
\[
\rho \circ D_A= \rho \circ (v\otimes\operatorname{id})\circ\rho=(v\otimes \operatorname{id}\otimes \operatorname{id})\circ(\Delta\otimes\operatorname{id})\circ\rho=
(D_H\otimes\operatorname{id})\circ \rho=(\operatorname{id}\otimes D_A)\circ\rho,
\]
which implies \(\rho(\ker D_A)\subseteq\ker D_H\otimes\ker D_A\). Thus, \(\rho\) restricts to a  \(\ker D_H\)-coaction on \(\ker D_A\). From \(C\subset \ker D_A\), we deduce 
\[
C=\{a\in \ker D_A\mid \rho
(a)=1\otimes a\}.\]
Altogether, we can apply the induction hypothesis to \((\ker D_H, \ker D_A, \rho|_{\ker D_A}, p|_{\ker D_A})\) and get a graded algebra isomorphism
\begin{align} \label{eq:iso-ker-DA-DH}
\ker D_A\cong C\otimes\ker D_H,
\end{align}
and a graded algebra morphism $r:\ker D_A\to C$ satisfying \(r|_C=\operatorname{id}_C\). Since \(h\) is algebraically independent over \(\ker D_H\), \(x\) over \(\ker D_A\), and
\(\deg x=\deg h=d\), the isomorphism in \cref{eq:iso-ker-DA-DH} extends to
\[
A=(\ker D_A)[x]\simeq C\otimes(\ker D_H)[h]=C\otimes H.
\]
Finally, $r\circ\theta_A:A\to C$ is a graded algebra morphism, and for $c\in C\subseteq\ker D_A$
we have $r(\theta_A(c))=r(c)=c$.
\end{proof}

\begin{proof}[Proof of Theorem \ref{thm:coaction} (ii), (iii)] We abbreviate \(QM^f=\QQ[\gf(2),\gf(4),\gf(6)]\), and write
\[
C=\{f\in\fmes\mid \rho(f)=1\otimes f\}.
\] 
By Definition of $\rho$ we have
\[
\rho(\gf(k))=q(\gf(k))\otimes 1+1\otimes\gf(k),\quad k\geq1.
\] 
Since
\(\gf(2j)\in\ker q\) for \(j=1,2,3\), this gives
\(\rho(\gf(2j))=1\otimes\gf(2j)\). The multiplicativity of \(\rho\) shows that \(QM^f\subset C\). 

For \(N\geq6\), let \(A_N\) and \(H_N\) be the subalgebras of \(\fmes\) and \(\fmeshat\) generated by their homogeneous components of weights at most \(N\). Since each weight component is finite dimensional, these algebras are finitely generated. The weight grading implies
\[
 \rho(A_N)\subseteq H_N\otimes A_N,
 \qquad
 \Delta(H_N)\subseteq H_N\otimes H_N.
\]
Thus, \(H_N\) is a finitely generated, commutative, connected graded Hopf algebra. Hence
Lemma~\ref{lem:graded-hopf-slice} applies to
\((H_N,A_N,\rho|_{A_N},q|_{A_N})\) and yields a graded algebra morphism
\begin{align} \label{eq:retr_rN}
 r_N:A_N\longrightarrow C_N,
 \qquad C_N=\{f\in A_N\mid\rho(f)=1\otimes f\},
\end{align}
with \(r_N|_{C_N}=\operatorname{id}\). By the first part of the proof and as \(N\geq 6\), we have \(QM^f\subset C_N\).

Let \(f\in C\) be homogeneous of weight \(m\geq0\). We show
\(f\in QM^f\) by induction on \(m\). For \(m=0\) we have \(f\in\fmes_0=\QQ\subseteq QM^f\).
Let \(m>0\) and choose \(N\geq\max(m,6)\), so that \(f\in C_N\).
The compatibility of \(\rho\) with \(q:\fmes\to \fmeshat\) gives
\[
\Delta(q(f))=1\otimes q(f).
\]
As \(q(f)\) has positive weight, we get \((\operatorname{id}\otimes\varepsilon)\Delta(q(f))=1\otimes\varepsilon(q(f))=0\). On the other hand, \(\varepsilon\) is the counit, hence \((\operatorname{id}\otimes\varepsilon)\Delta(q(f))=\operatorname{id}(q(f))= q(f).\) So, we deduce \(q(f)=0\). As $f$ lies in the kernel of $q$, we can write
\[
f=\gf(2)g_2+\gf(4)g_4+\gf(6)g_6
\]
with homogeneous \(g_j\in\fmes\) of weight \(m-j\). Since \(m-j\leq m\leq N\), we
have \(g_j\in A_N\). Now apply the morphism
\cref{eq:retr_rN}: with \(r_N|_{C_N}=\operatorname{id}\), we get
\[
f=\gf(2)\,r_N(g_2)+\gf(4)\,r_N(g_4)+\gf(6)\,r_N(g_6).
\]
Each \(r_N(g_j)\) lies in \(C_N\subseteq C\) and is
homogeneous of weight \(<m\), hence belongs to \(QM^f\) by the induction hypothesis. Therefore \(f\in QM^f\). Thus, we also have \(C\subset QM^f\), and hence Theorem \ref{thm:coaction} (ii) is proven.

By Corollary \ref{cor:enveloping}, the algebra \(\fmeshat\) is a polynomial algebra.
Choose homogeneous polynomial generators \((\overline{g}_i)_{i\in I}\) of \(\fmeshat\), so
that \(\fmeshat=\QQ[\overline{g}_i\mid i\in I]\) with finitely many \(\overline{g}_i\) in each weight.
Since \(q:\fmes\to \fmeshat\) is surjective and graded, we can choose homogeneous
\(g_i\in\fmes\) of the same weight with \(q(g_i)=\overline g_i\). As
\(\fmeshat\) is free as a commutative algebra, the assignment \(\overline{g}_i\mapsto g_i\)
extends uniquely to a graded algebra morphism \(s:\fmeshat\longrightarrow\fmes\).
By construction we have \(q\circ s=\operatorname{id}\). We get a graded algebra morphism
\[
\Phi:QM^f\otimes\fmeshat\longrightarrow\fmes,\qquad
c\otimes b\longmapsto c\,s(b),
\]
which is the identity on \(QM^f\otimes1=QM^f\).

We show that \(\Phi\) is surjective by induction on the weight. Let
\(f\in\fmes\) be homogeneous of weight \(m\). Since
\(q(f)\in\fmeshat_m\), 
the element \(s(q(f))\) lies in the image of \(\Phi\), and we have
\[
q\bigl(f-s(q(f))\bigr)=q(f)-q(f)=0 .
\]
This means \(f-s(q(f))\) lies in the kernel of \(q\), so we can write
\[
f-s(q(f))=\gf(2)h_2+\gf(4)h_4+\gf(6)h_6
\]
with homogeneous \(h_j\in\fmes\) of weight \(m-j\). By induction, each \(h_j\)
lies in the image of \(\Phi\), and so do \(\gf(2),\gf(4),\gf(6)\in QM^f\). We conclude \(f\in\operatorname{im}\Phi\).

It remains to compare dimensions. Fix a weight \(m\) and choose
\(N\geq\max(m,6)\). By Lemma~\ref{lem:graded-hopf-slice} and Theorem \ref{thm:coaction} (ii), there is a graded algebra isomorphism
\[
A_N\cong QM^f\otimes H_N.
\]
Comparing the
weight-\(m\) components, we obtain
\( \dim_\QQ\fmes_m
=\dim_\QQ\bigl(QM^f\otimes\fmeshat\bigr)_m\). Thus \(\Phi\) is a surjective graded linear map whose source and target have the
same finite dimension in every weight, hence \(\Phi\) is an isomorphism of graded
algebras. This proves Theorem \ref{thm:coaction} (iii).
\end{proof}

\subsection{The coaction and quasi-modularity} \label{subsec:quasimodular-criterion}

\begin{proof}[Proof of Theorem \ref{thm:quasimodular-kernel}]
We show that for \(\partial_n=(\pi_n\otimes\operatorname{id})\circ \rho\) where \(\pi_n:\fmeshat\to \mathfrak{L}_n\) is defined in \cref{eq:pi_n}, we have
\[
\QQ[\gf(2),\gf(4),\gf(6)]=\bigcap_{n\geq1} \ker \partial_n.
\]
For \(\lambda\in (\fmeshat)^\vee\), write
\[
d_\lambda=(\lambda\otimes\operatorname{id})\circ \rho.
\]
By definition, the elements \(\mathfrak L_n^\vee\) are precisely the weight-\(n\) primitive elements of \((\fmeshat)^\vee\), hence their associated maps \(d_\lambda\) are derivations. 
Suppose that all \(\partial_n\) vanish on \(f\). Then by construction, \(d_\lambda(f)=0\) for every primitive \(\lambda\in \mathfrak{L}^\vee\). For \(\lambda_1,\ldots,\lambda_r\in \mathfrak{L}^\vee\), coassociativity gives
\[
 d_{\lambda_1\cdots\lambda_r}
 =d_{\lambda_r}\circ\cdots\circ d_{\lambda_1},
\]
where the product on the left is convolution in \((\fmeshat)^\vee\). By Corollary \ref{cor:enveloping}, these products span the positive weight part of \((\fmeshat)^\vee\). Therefore, all positive weight terms in the left factor of \(\rho(f)\) vanish, i.e.\ \(\rho(f)=1\otimes f\). By Theorem \ref{thm:coaction}\,(ii), we deduce \(f\in\QQ[\gf(2),\gf(4),\gf(6)]\). Conversely, any \(f\in\QQ[\gf(2),\gf(4),\gf(6)]\) satisfies by Theorem \ref{thm:coaction} (ii)
\[
\partial_n(f)=(\pi_n\otimes\operatorname{id})\rho(f)=\pi_n(1)\otimes f=0,\qquad n\geq1.
\]
\end{proof}

\section{The coproduct on subspaces}\label{sec:nozeros}

\subsection{Subalgebra with entries $\geq 1$}
Let \(\QBpos\subseteq\QB^0\) be the span of all words in the letters \(b_k\) with \(k\geq1\).  The corresponding bimould is
\begin{equation}\label{eq:one-row-series}
\begin{aligned}
 \genA(X_1,\ldots,X_r)
 &:=
 \genA\bi{X_1,\ldots,X_r}{0,\ldots,0}=
 \genB\bi{X_1,\ldots,X_r}{0,\ldots,0}
 =
 \sum_{k_1,\ldots,k_r\geq1}
 b_{k_1}\cdots b_{k_r}
 X_1^{k_1-1}\cdots X_r^{k_r-1}.
\end{aligned}
\end{equation}

\begin{prop}\label{prop:nozeros}
\begin{enumerate}[label=(\roman*)]
\item The space \(\QBpos\) is a Hopf subalgebra of \((\QB^0,*,\Delta)\).  Its coproduct is explicitly given by
\begin{equation}\label{eq:coproduct-nozeros}
\Delta\genA(X_1,\ldots,X_r)=
\sum_{\substack{0\leq j\leq r\\
 0=r_0<n_1\leq r_1<\cdots<n_j\leq r_j\leq r}}
 Q_{\boldsymbol n,\boldsymbol r}^{\genA}(X_1,\ldots,X_r)
 \otimes
 \genA(X_{n_1},\ldots,X_{n_j}),
\end{equation}
where
\begin{align*}
Q_{\boldsymbol n,\boldsymbol r}^{\genA}
&=
\prod_{i=1}^{j}
\genA_{n_i-r_{i-1}-1}(X_{r_{i-1}+1}-X_{n_i},\ldots,X_{n_i-1}-X_{n_i})\,\tgenA_{r_i-n_i}
(X_{n_i+1}-X_{n_i},\ldots,X_{r_i}-X_{n_i}) \\
&\hspace{1cm}\cdot
\genA_{r-r_j}(X_{r_j+1},\ldots,X_r).
\end{align*}
\item The image of \(\QBpos\) in \(\fmeshat\) is a Hopf subalgebra.
\end{enumerate}
\end{prop}

An explicit recursive formula for \(\tgenA\) is
\begin{align}\label{eq:tildeA-nozeros}
\tgenA(X_1,\ldots,X_r)
&=-\genA(X_1,\ldots,X_r)
-\sum_{i=1}^{r-1}
\genA(X_1,\ldots,X_i)\,
\tgenA(X_{i+1},\ldots,X_r)\notag\\
&\hspace{0.4cm}+\sum_{i=1}^{r}
\frac{\genA(X_1,\ldots,X_{i-1})\tgenA(X_{i+1},\ldots,X_r)}{X_i} \\
&\hspace{0.4cm}-\sum_{i=1}^r\frac{\genA(X_1-X_i,\ldots,X_{i-1}-X_i)\tgenA(X_{i+1}-X_i,\ldots,X_r-X_i)}{X_i}. \nonumber
\end{align}

\begin{proof}
The quasi-shuffle product of two words in the letters \(b_k\), \(k\geq1\), again contains only such letters, so \(\QBpos\) is a subalgebra.  From Definition \ref{def:coproduct} it follows directly that \(\Delta\) preserves the number of \(b_0\). In particular, it preserves the space \(\QBpos\). Being graded and connected, it is a Hopf subalgebra. The formula in \cref{eq:coproduct-nozeros} is directly obtained from Definition \ref{def:coproduct} by setting \(Y_1=\cdots=Y_r=0\). The map from \(\QBpos\) to \(\fmeshat\) is a Hopf algebra morphism by Theorem \ref{thm:A}\,(ii), hence the image of \(\QBpos\) in \(\fmeshat\) is a Hopf subalgebra.
\end{proof}

Note that the formula \cref{eq:coproduct-nozeros} has exactly the shape of Goncharov's coproduct for the generating series of multiple zeta values \cite{G} (see also \cite{BT}).

Conjecturally, the map \(\QBpos\to \fmeshat\) is surjective. More precisely, the first author conjectured that every element of \(\fmeshat\) can be written in terms of the classes \(\gfh(k_1,\ldots,k_r)\) with \(k_i\geq1\), see \cite{Ba1}.  The analogous statement for the multiple \(q\)-zeta values studied in \cite{BK1} was recently proved by Hirose, Maesaka and Watanabe \cite{HMW}.

\begin{example}
We have
\begin{align*}
\tgenA(X_1)&=-\genA(X_1), \\
\tgenA(X_1,X_2)
&=\genA(X_2,X_1)
+\frac{\genA_1(X_1)-\genA_1(X_2)}{X_1-X_2}+\frac{\genA_1(X_2-X_1)-\genA_1(X_2)}{X_1} \\ &\hspace{0.4cm}+\frac{\genA_1(X_1)-\genA_1(X_1-X_2)}{X_2}.
\end{align*}
Thus, in depth two \cref{eq:coproduct-nozeros} reads
\begin{align*}
\Delta\genA(X_1,X_2)
&=\genA(X_1,X_2)\otimes1+1\otimes\genA(X_1,X_2)+\genA(X_2)\otimes\genA(X_1)-\genA(X_2-X_1)\otimes\genA(X_1) \\
&\hspace{0.4cm}+\genA(X_1-X_2)\otimes\genA(X_2).
\end{align*}
For example, we get
\begin{equation}\label{eq:coprod_33_333}
\begin{aligned}
\Delta(b_3b_3)&=b_3b_3\otimes1
+b_3\otimes b_3 +1\otimes b_3b_3, \\
\Delta(b_3b_3b_3)&=b_3b_3b_3\otimes1+ b_3b_3\otimes b_3+ b_3\otimes b_3b_3+1\otimes b_3b_3b_3.
\end{aligned}
\end{equation}
\end{example}

\subsection{Subalgebra with entries $\geq 2$} Define
\begin{equation}\label{eq:Ef}
\begin{aligned}
\fames
&:=\left\langle
\gf(k_1,\ldots,k_r)\ \middle|\
r\geq0,\ k_1,\ldots,k_r\geq2
\right\rangle_{\QQ}\subseteq\fmes,\\
\fameshat
&:=\left\langle
\gfh(k_1,\ldots,k_r)\ \middle|\
r\geq0,\ k_1,\ldots,k_r\geq2
\right\rangle_{\QQ}\subseteq\fmeshat,
\end{aligned}
\end{equation}
where the empty index for \(r=0\) denotes the unit. Thus \(\fameshat\) is the image of \(\fames\) under the projection \(q:\fmes\to\fmeshat\).
In the following, we prove Theorem \ref{thm:classicalcoproduct}. As before for any bimould \(A\), we abbreviate 
\[
A(X_1,\ldots,X_r)=A\bi{X_1,\ldots,X_r}{0,\ldots,0}.
\]
Define the space
\begin{equation}\label{eq:classical-annihilator}
\mathfrak n=\left\{A\in\baripol_{\underline{il},swap}\ \middle|\
[X_1^{e_1}\cdots X_r^{e_r}]A(X_1,\ldots,X_r)=0
\text{ for all }r\geq1,\ e_i\geq1\right\},
\end{equation}
where \([X_1^{e_1}\cdots X_r^{e_r}]A(X_1,\ldots,X_r)\) denotes the coefficient of \(X_1^{e_1}\cdots X_r^{e_r}\) in \(A(X_1,\ldots,X_r)\). The Lie algebra \((\baripol_{\underline{il},swap},\uri)\) was introduced in Subsection \ref{subsec:graded-dual}.
\begin{lem}\label{lem:classical-uri-ideal}
The subspace $\mathfrak n$ is an ideal of the Lie algebra \((\baripol_{\underline{il},swap},\uri)\).
\end{lem}
\begin{proof}
If $B\in\mathfrak n$, then also $\lambda(B)$ as defined in \cref{eq:lambda-recursion} satisfies for all \(r\geq1\)
\begin{align} \label{eq:coeffs_lambdaB}
[X_1^{e_1}\cdots X_r^{e_r}]\lambda(B)(X_1,\ldots,X_r)=0 \qquad \text{for all } e_i\geq1.
\end{align}
This follows easily by induction on $r$ from the formula \cref{eq:lambda-recursion}. 

We first show that for any \(B\in \baripol_{\underline{il},swap}\), we have \(\uri(\xi_1,B)\in \mathfrak{n}\) where \(\xi_1\in \baripol_{\underline{il},swap}\) is the bimould with depth-one component \(1\) and all other components zero. As \((\baripol_{\underline{il},swap},\uri)\) is a Lie algebra, we immediately get \(\uri(\xi_1,B)\in \baripol_{\underline{il},swap}\). Thus, it suffices to show that the coefficient of any \(X_1^{e_1}\cdots X_r^{e_r}\) with all \(e_i\geq1\) in \(\uri(\xi_1,B)\) vanishes.

Specializing \cref{eq:preuri-lambda} at \(X_1=\ldots=X_r=0\) gives
\begin{align*}
&\preuri(A,B)\bi{0,\ldots,0}{Y_1,\ldots,Y_r}
=\muop(A,B)\bi{0,\ldots,0}{Y_1,\ldots,Y_r}\\
&+\sum_{1\leq c<d\leq r}
A\bi{0,\ldots,0}{Y_1,\ldots,Y_{c-1},Y_{c:d},Y_{d+1},\ldots,Y_r}
\left(B\bi{0,\ldots,0}{Y_c,\ldots,Y_{d-1}}+\lambda(B)\bi{0,\ldots,0}{Y_{c+1},\ldots,Y_d}\right).
\end{align*}
With \(\lambda(\xi_1)=-\xi_1\), we then get
\begin{equation}\label{eq:xi1-uri-zeroX}
\uri(\xi_1,B)\bi{0,\ldots,0}{Y_1,\ldots,Y_r}
=(B_{r-1}+\lambda(B)_{r-1})\bi{0,\ldots,0}{Y_2,\ldots,Y_r}.
\end{equation}
For $r=2$, this vanishes since $\lambda(B)_1=-B_1$. If $r\geq3$, we use the swap invariance of \(\uri(\xi_1,B)\) applied to \cref{eq:xi1-uri-zeroX} and get
\begin{align*}
\uri(\xi_1,B)(X_1,\ldots,X_r)
&=(B_{r-1}+\lambda(B)_{r-1})
\bi{0,\ldots,0}{X_{r-1}-X_r,X_{r-2}-X_{r-1},\ldots,X_1-X_2} 
\end{align*}
By definition of \(\lambda(B)\) as in \cref{eq:lambda-recursion}, the term \(B_{r-1}\) cancels, the first fraction in \(\lambda(B)_{r-1}\) is independent of $X_r$, and the second fraction is independent of $X_1$. Thus, the coefficient of every \(X_1^{e_1}\cdots X_r^{e_r}\) with all \(e_i\geq1\) in \(\uri(\xi_1,B)(X_1,\ldots,X_r)\) must vanish, proving $\uri(\xi_1,B)\in\mathfrak n$.

Now take \(A\in\baripol_{\underline{il},swap}\) and \(B\in\mathfrak n\), we show \(\uri(A,B)\in\mathfrak n\). Specializing \cref{eq:preuri-lambda} at $Y_1=\ldots=Y_r=0$ gives
\begin{align} \label{eq:preuriAB_X}
&\preuri(A,B)(X_1,\ldots,X_r)
=\muop(A,B)(X_1,\ldots,X_r)\notag\\
&\quad+\sum_{1\leq c<d\leq r}A(X_1,\ldots,X_{c-1},X_d,\ldots,X_r)
B(X_c-X_d,\ldots,X_{d-1}-X_d)\\
&\quad+\sum_{1\leq c<d\leq r}A(X_1,\ldots,X_c,X_{d+1},\ldots,X_r)
\lambda(B)(X_{c+1}-X_c,\ldots,X_d-X_c),\notag
\end{align} 
In the second line, the variables \(X_c,\ldots,X_{d-1}\) occur only in \(B\) and as \(B\in \mathfrak n\) any coefficient of \(X_c^{e_c}\cdots X_d^{e_d}\) with all \(e_i\geq1\) in \(B)\) vanishes. This implies that any coefficient of \(X_1^{e_1}\cdots X_r^{e_r}\) with all \(e_i\geq1\) in the second line vanishes. The same argument can be applied to the third line using \cref{eq:coeffs_lambdaB}. Evidently, also the coefficient of \(X_1^{e_1}\cdots X_r^{e_r}\) with all \(e_i\geq1\) in \(\muop(A,B)(X_1,\ldots,X_r)\) vanishes as \(B\in\mathfrak n\). This shows
\[
[X_1^{e_1}\cdots X_r^{e_r}]\preuri(A,B)(X_1,\ldots,X_r)=0 \qquad \text{for all } e_i\geq1.
\]
For \(\preuri(B,A)\), we again have \([X_1^{e_1}\cdots X_r^{e_r}]\muop(B,A)(X_1,\ldots,X_r)=0\) for all \(e_i\geq1\). If we consider the second and third line of \(\preuri(B,A)\) for any fixed choice \(c,d\) the variables \(X_1,\ldots,X_{c-1},X_{d+1},\ldots,X_r\) only occur in \(B\). The only additional argument of $B$ is $X_d$ in the second line and $X_c$ in the third line. So as \(B\in \mathfrak n\), the only possibility to get a nonzero coefficient of some \(X_1^{e_1}\cdots X_r^{e_r}\) with all \(e_i\geq1\) is to consider the terms (for fixed \(c,d\))
\begin{align} \label{eq:preuriBA_nonzero}
B(X_1,\ldots,X_{c-1},0,X_{d+1},\ldots,X_r)(A(X_c-X_d,\ldots,X_{d-1}-X_d)+\lambda(A)(X_{c+1}-X_c,\ldots,X_d-X_c)).
\end{align}
Evaluating \cref{eq:preuriAB_X} for \(A=\xi_1\) and \(B=A\), we observe that \cref{eq:preuriBA_nonzero} is equal to
\[
B(X_1,\ldots,X_{c-1},0,X_{d+1},\ldots,X_r)\uri(\xi_1,A)(X_c,\ldots,X_d).
\]
This implies that any coefficient of \(X_1^{e_1}\cdots X_r^{e_r}\) with all \(e_i\geq1\) in this expression must vanish as we already proved that \(\uri(\xi_1,A)\in\mathfrak n\). Altogether this shows
\[
[X_1^{e_1}\cdots X_r^{e_r}]\uri(A,B)(X_1,\ldots,X_r)=0 \qquad \text{ for all } e_i\geq1.
\]
Evidently, we also have \(\uri(A,B)\in \baripol_{\underline{il},swap}\) proving \(\uri(A,B)\in\mathfrak n\).
\end{proof}

\begin{lem}\label{lem:primitive-generation}
Let \(\mathfrak g\) be a positively graded Lie algebra, and
\(I\subseteq U(\mathfrak{g})\) be a graded subspace which vanishes under the counit and is a right ideal
and a coideal, i.e.
\[
\varepsilon(I)=0,\qquad I\cdot U(\mathfrak{g})\subseteq I,\qquad  
\Delta(I)\subseteq I\otimes U(\mathfrak{g})+U(\mathfrak{g})\otimes I.
\]
Put \(\mathfrak{n}:=I\cap\mathfrak{g}\). Then \(\mathfrak n\) is a Lie subalgebra of \(\mathfrak g\) and \(I=\mathfrak n\cdot U(\mathfrak{g})\).
\end{lem}

\begin{proof}
For \(n,n'\in\mathfrak n\), the commutator \([n,n']=nn'-n'n\) is
primitive and lies in \(I\), as \(I\) is a right ideal. Hence \(\mathfrak n\) is a Lie
subalgebra of \(\mathfrak g\), and \(\mathfrak n\cdot U(\mathfrak g)\subseteq I\).

Put \(J:=\mathfrak n\cdot U(\mathfrak g)\), so we want to show that \(I=J\). As \(I\) is a right ideal, we have \(J\subseteq I\), thus we show \(I\subseteq J\). Since the elements of \(\mathfrak n\) are
primitive and \(\Delta\) is an algebra morphism, we have for \(n\in\mathfrak n\) and \(u\in U(\mathfrak g)\)
\[
\Delta(nu)=(n\otimes 1+1 \otimes n)\,\Delta(u)
\in J\otimes U(\mathfrak g)+U(\mathfrak g)\otimes J.
\]
So \(J\) is a coideal and moreover we have \(\varepsilon(J)=0\), as \(\varepsilon(\mathfrak n)=0\). This implies that \(U(\mathfrak g)/J\)
is a graded connected coalgebra. Choose a graded complement \(\mathfrak c\) of
\(\mathfrak n\) in \(\mathfrak g\),
\[
\mathfrak g= \mathfrak n\oplus \mathfrak c,
\] 
and a homogeneous ordered basis \(B=(B_{\mathfrak n}, B_{\mathfrak c})\) of \(\mathfrak g\) where \(B_{\mathfrak n}\) is a basis of \(\mathfrak n\) and \(B_{\mathfrak c}\) a basis of \(\mathfrak c\). By the
Poincar\'e--Birkhoff--Witt theorem, the ordered monomials in this basis \(B\) form a
basis of \(U(\mathfrak g)\). Since \(\mathfrak n\) is a Lie subalgebra of \(\mathfrak g\), we get that \(J\) is spanned by those monomials containing at
least one factor from \(B_{\mathfrak n}\). Hence, the ordered monomials in the basis
\(B_{\mathfrak c}\) induce a basis of \(U(\mathfrak{g})/J\). We deduce that \(U(\mathfrak{g})/J\) is isomorphic as a coalgebra to the symmetric coalgebra
on \(\mathfrak c\), whose primitive elements are exactly the elements of
\(\mathfrak c\). Hence, the primitive elements of \(U(\mathfrak{g})/J\) are
the images of the elements of \(\mathfrak c\), or equivalently, since
\(\mathfrak g=\mathfrak n\oplus\mathfrak c\) and \(\mathfrak n\subseteq J\), the images of the elements of \(\mathfrak g\).

Finally, we show now \(I\subseteq J\) by induction on the weight. Let
\(u\in I\) be homogeneous of weight \(n>0\) and assume that all elements of \(I\) of
weight \(<n\) lie in \(J\). Then we have for the reduced coproduct
\[
\overline\Delta(u)=\Delta(u)-u\otimes1-1\otimes u\in J\otimes U(\mathfrak g)+U(\mathfrak g)\otimes J,
\]
Thus, the
image of \(u\) in \(U(\mathfrak{g})/J\) is primitive, and by the previous part there is \(g\in\mathfrak g\) with \(u-g\in J\). Since \(u\in I\) and 
\(u-g\in J\subseteq I\), we also have \(g\in I\). We deduce \(g\in I\cap\mathfrak g=\mathfrak n\subseteq J\), and hence
\(u\in J\).
\end{proof}

\begin{proof}[Proof of Theorem \ref{thm:classicalcoproduct}]
Let \(\QBtwo\) be the subspace of \(\QB^0\) spanned by \(1\) and the words \(b_{k_1}\cdots b_{k_r}\) with \(k_i\geq2\). Evidently, \((\QBtwo,*)\) is an algebra and \(\pi(\QBtwo)=\fameshat\). By definition we have \([X_1^{e_1}\cdots X_r^{e_r}]\genA(X_1,\ldots,X_r)\in \QBtwo\) for all \(e_i\geq1\). Hence, by induction on \(r\) we obtain from \cref{eq:tildeA-nozeros} that
\begin{equation}\label{eq:tilde-classical-coefficients}
[X_1^{e_1}\cdots X_r^{e_r}]\tgenA_r(X_1,\ldots,X_r)\in\QBtwo
\qquad(e_1,\ldots,e_r\geq1).
\end{equation}

In the coproduct formula \cref{eq:coproduct-nozeros}, the variables \(X_i\) with \(i\notin\{n_1,\ldots,n_j\}\) only occur in the left tensor product factor and also just in one argument. So considering the coefficients of monomials \(X_1^{e_1}\cdots X_r^{e_r}\) with all \(e_i\geq1\) implies 
\begin{equation}\label{eq:classical-one-sided}
\Delta(\QBtwo)\subseteq\QBtwo\otimes\QBpos,
\qquad
\Delta(\fameshat)\subseteq\fameshat\otimes\fmeshat.
\end{equation}
Define
\[
I=\{\psi\in (\fmeshat)^\vee\mid \psi(f)=0\text{ for all }f\in\fameshat\}.
\]
Since \(\fameshat\) is a unital graded subalgebra, \(I\) is a graded coideal which maps to zero under the counit of \((\fmeshat)^\vee\). From the second inclusion in \cref{eq:classical-one-sided} we immediately derive that \(I\) is a right ideal 
\begin{align} \label{eq:I_rightideal}
I\star (\fmeshat)^\vee\subseteq I,
\end{align} where \(\star\) is the convolution product in \((\fmeshat)^\vee\). So applying Lemma \ref{lem:primitive-generation} to \(((\fmeshat)^\vee,\star,\Delta)\), we obtain that 
\begin{equation}\label{eq:classical-primitive-generation}
I=(I\cap\operatorname{Prim}((\fmeshat)^\vee))\star (\fmeshat)^\vee.
\end{equation}
Under the isomorphism \(A\mapsto-\ell_A\) from Lemma \ref{lem:Lie_iso_BARI_Prim}, the Lie algebra \(I\cap \operatorname{Prim}((\fmeshat)^\vee)\) corresponds to $\mathfrak n$ from \cref{eq:classical-annihilator}, since
\[
\ell_A(\gfh(k_1,\ldots,k_r))
=[X_1^{k_1-1}\cdots X_r^{k_r-1}]A_r\bi{X_1,\ldots,X_r}{0,\ldots,0}.
\]
Thus by Lemma \ref{lem:classical-uri-ideal}, we have for \( x\in\operatorname{Prim}((\fmeshat)^\vee)\) and \(y\in I\cap \operatorname{Prim}((\fmeshat)^\vee)\) that
\begin{align} \label{eq:IcapPrim_Lieideal}
[x,y]\in I\cap \operatorname{Prim}((\fmeshat)^\vee).
\end{align} So for any \(\psi\in (\fmeshat)^\vee\), we get with \cref{eq:classical-primitive-generation} and \cref{eq:I_rightideal}
\[
x\star(y\star \psi)=y\star(x\star \psi)+[x,y]\star \psi\in I.
\]
By \cref{eq:classical-primitive-generation},
the elements \(y\star\psi\) span \(I\), so \(x\star I\subseteq I\) for every \( x\in\operatorname{Prim}((\fmeshat)^\vee)\). As \((\fmeshat)^\vee\) is generated by its primitive elements, we get
\((\fmeshat)^\vee\star I\subseteq I\), and together with \cref{eq:I_rightideal}
the subspace \(I\) is a two-sided ideal. For $f\in\fameshat$, $\phi\in I$ and $\psi\in (\fmeshat)^\vee$, it follows that
\[
(\phi\otimes \psi)(\Delta f)=(\phi\star \psi)(f)=0,
\qquad
(\psi\otimes \phi)(\Delta f)=(\psi\star \phi)(f)=0.
\]
Each weight component of \(\fmeshat\) is finite dimensional, so for every weight
\(n\) the subspace \(\fameshat_n\) is the annihilator of \(I_n\) in \(\fmeshat_n\),
i.e.\ \(\fameshat_n=\{h\in\fmeshat_n\mid\phi(h)=0\text{ for all }\phi\in I_n\}\).
Let 
\[
(\Delta f)_{(n,m)}=\sum_i h_i\otimes g_i\in\fmeshat_n\otimes\fmeshat_m
\] 
be the component of
\(\Delta f\) of bi-weight \((n,m)\), where the \(g_i\in\fmeshat_m\) are linearly
independent. Choosing \(\psi\in(\fmeshat_m)^\vee\) dual to the \(g_i\), the first
identity gives \(\phi(h_i)=0\) for all \(\phi\in I_n\), hence
\(h_i\in\fameshat_n\) and \((\Delta f)_{(n,m)}=\sum\nolimits_i h_i\otimes g_i\in\fameshat_n\otimes\fmeshat_m\).
In the same way, the second identity gives \((\Delta f)_{(n,m)}\in\fmeshat_n\otimes\fameshat_m\),
and therefore \((\Delta f)_{(n,m)}\in\fameshat_n\otimes\fameshat_m\). Hence
\(\Delta(\fameshat)\subseteq\fameshat\otimes\fameshat\).
\end{proof}

\begin{example}\label{ex:classical-depth23}
From \cref{eq:depth-two-coeff}, we derive for \(k_1,k_2\geq2\)
\begin{align*}
&\Delta\gfh(k_1,k_2)= \gfh(k_1,k_2)\otimes1+1\otimes \gfh(k_1,k_2)+\gfh(k_2) \otimes \gfh(k_1)\\
&+\sum_{\substack{\ell_1+\ell_2=k_1+k_2 \\ \ell_1,\ell_2\geq1}}
\left((-1)^{k_1+\ell_1}\binom{\ell_1-1}{k_1-1}-(-1)^{k_2+\ell_1}\binom{\ell_1-1}{k_2-1}\right)
\gfh(\ell_1)\otimes \gfh(\ell_2).
\end{align*}
We do not have terms with \(\ell_1=1\) because of the binomial coefficients. For \(\ell_2=1\) the left tensor product vanishes as either \(\gfh(\ell_1)\in I_{\mathrm{ev}}\) for \(\ell_1\) even or the coefficient equals 
\[
\big((-1)^{k_2-1}-(-1)^{k_1-1}\big)\binom{k_1+k_2-2}{k_1-1}
\] 
which is zero for \(\ell_2=k_1+k_2-1\) odd.

In depth \(3\), consider for example
\begin{align*}
&\Delta\gfh(2,2,3)=\gfh(2,2,3)\otimes1+1\otimes\gfh(2,2,3)
+\gfh(2,2)\otimes\gfh(3)-2\,\gfh(3)\otimes\gfh(2,2)\\
&+\gfh(2)\otimes\gfh(2,3)+6\,\gfh(4)\otimes\gfh(2,1)
+\bigl(10\,\gfh(5)-2\,\gfh(2,3)-2\,\gfh(3,2)\bigr)\otimes\gfh(2)\\
&+\bigl(6\,\gfh(2,4)+6\,\gfh(3,3)+3\,\gfh(4,2)-15\,\gfh(6)\bigr)\otimes\gfh(1).
\end{align*}
The term \(\gfh(4)\otimes\gfh(2,1)\) vanishes as \(\gfh(4)=0\). As we have \(\gfh(1)\neq 0\), we deduce from Theorem \ref{thm:classicalcoproduct} that the left tensor product factor of \(\gfh(1)\) vanishes (we also use \(\gfh(6)=0\)):
\[
2\,\gfh(2,4)+2\,\gfh(3,3)+\gfh(4,2)=0.
\]
In particular, that the coproduct \(\Delta\) restricts to the subspace \(\fameshat\) implies relations among the formal multiple Eisenstein series.
\end{example}

\begin{remark}
As in Example \ref{ex:classical-depth23}, considering the part in \(\Delta\gfh(k_1,\ldots,k_r)\) for \(k_1,\ldots,k_r\geq2\) in which the right tensor product factor is given by \(\gfh(1)\) yields
\begin{align*}
&\sum_{1\leq n\leq s\leq r}(-1)^{k_n-1}
\sum_{\substack{h_j\geq0\ (1\leq j\leq s,\ j\ne n)\\
\sum_{j\ne n}h_j=k_n-1}}
\left(\prod_{\substack{1\leq j\leq s\\j\ne n}}\binom{k_j+h_j-1}{k_j-1}\right)\\
&\hspace{8mm}\cdot
\gfh(k_1+h_1,\ldots,k_{n-1}+h_{n-1})
\pi\bigl(t(b_{k_{n+1}+h_{n+1}}\cdots b_{k_s+h_s})\bigr)\gfh(k_{s+1},\ldots,k_r)=0,
\end{align*}
where $\pi$ is the projection from \cref{eq:pi}. The $\QQ$-linear map $t:\QBtwo\to\QBtwo$ is defined by $t(1)=1$ and, for $a_1,\ldots,a_s\geq2$, by the recursion
\begin{align*}
&t(b_{a_1}\cdots b_{a_s})
=-\sum_{i=1}^s b_{a_1}\cdots b_{a_i}*t(b_{a_{i+1}}\cdots b_{a_s})\\
&\quad+\sum_{i=1}^s(-1)^{a_i+1}
\sum_{\substack{h_j\geq0\ (j\ne i)\\\sum_{j\ne i}h_j=a_i}}
\left(\prod_{j\ne i}\binom{a_j+h_j-1}{a_j-1}\right)
b_{a_1+h_1}\cdots b_{a_{i-1}+h_{i-1}}*t(b_{a_{i+1}+h_{i+1}}\cdots b_{a_s+h_s}).
\end{align*}
\end{remark}

\section{Relations of formal multiple Eisenstein series}\label{sec:mes-relations}

The dimension conjectures for \(q\)-analogues of multiple zeta values \cite{BK2} together with the isomorphism given in \cref{eq:splitting}, lead to the expectation
\begin{align}\label{eq:dimension}
\sum_{k\geq0}\dim_\QQ\bigl(\fmeshat\bigr)_k X^k
&\overset{?}{=}
\frac{1}{1-\mathsf D(X)\mathsf O(X)+\mathsf D(X)\mathsf W(X)}\notag\\
&=1+X+X^2+3X^3+4X^4+8X^5+14X^6+24X^7+\cdots,
\end{align}
where
\begin{equation*}
\mathsf D(X)=\frac{1}{1-X^2},\qquad
\mathsf O(X)=\frac{X}{1-X^2},\qquad
\mathsf S(X)=\frac{X^{12}}{(1-X^4)(1-X^6)}.
\end{equation*}
Here \(\mathsf S(X)\) is the generating series of the dimensions of cusp forms for \(\operatorname{SL}_2(\ZZ)\), and 
\[
\mathsf W(X)=X^4\,\mathsf D(X)+2\,\mathsf S(X)
\]
is the generating series of the dimensions of the spaces of period polynomials. Concretely, period polynomials are homogeneous polynomials \(P\in\QQ[X,Y]\) of degree \(k-2\) satisfying
\begin{equation}\label{eq:period-poly}
 P(X,Y)+P(Y,-X)=0,
 \qquad
 P(X,Y)+P(X-Y,X)+P(Y,Y-X)=0.
\end{equation}
We denote the space of all these polynomials by \(W_k\). It decomposes into \(W_k=W_k^+\oplus W_k^-\) with 
\[
W_k^{\pm}=\{P\in W_k \mid P(Y,X)=\pm P(X,Y)\}, 
\]
and the space \(W_k^-\), respectively \(W_k^+\), consists of the polynomials in \(W_k\) which are even, respectively odd, in both variables.  By the theory of period polynomials, we have 
\[
\dim_\QQ W_k^-=\dim_\QQ M_k\qquad \dim_\QQ W_k^+=\dim_\QQ S_k,
\]
where \(M_k\) and \(S_k\) denote the spaces of modular forms and cusp forms of weight \(k\) for \(\operatorname{SL}_2(\ZZ)\).  In \(W_k^-\), the polynomial \(X^{k-2}-Y^{k-2}\) corresponds to the Eisenstein series, and the subspace of polynomials without the monomials \(X^{k-2}\) and \(Y^{k-2}\) has dimension \(\dim_\QQ S_k\) and corresponds to the cusp forms. Hence, we indeed obtain
\[
\sum_{k\geq 0} \dim_\QQ W_k X^k=\sum_{\substack{k\geq4\\k\text{ even}}}
\dim_\QQ M_k\,X^k+\mathsf S(X)=\mathsf W(X).
\]
In the following, we use the coproduct on \(\fmeshat\) from Theorem \ref{thm:A} (ii) to explain why \(\mathsf W(X)\), or more precisely the generating series of the dimensions of modular forms, occurs in \cref{eq:dimension}.

For \(u\in\QB^0\), let \(\widetilde\Delta(u)=\Delta(u)-u\otimes1-1\otimes u\) denote the reduced coproduct, and let \(\pi_{\mathrm{ev}}\colon\QB^0\to\QB^0/I_{\mathrm{ev}}\) denote the canonical projection. Fix \(k=2N\geq4\) and consider the map
\begin{align}
&\delta: \operatorname{span}_{\QQ}\{b_{k_1}b_{k_2}\mid k_1+k_2=k,\ k_1,k_2 \text{ odd}\} \to \QB^0/I_{\mathrm{ev}}\otimes\QB^0/I_{\mathrm{ev}}, \notag\\
&\delta=(\pi_{\mathrm{ev}}\otimes\pi_{\mathrm{ev}})\circ\widetilde\Delta.\label{eq:delta-oo}
\end{align}

\begin{thm}\label{thm:kernelM}
For all even \(k\geq4\), we have \(\dim_\QQ\ker\delta=\dim_\QQ M_k\).
\end{thm}

\begin{proof}
For \(0\leq i,j\leq N-1\), set 
\[
e_i=b_{2i+1}b_{k-2i-1},\qquad f_j=\pi_{\mathrm{ev}}(b_{2j+1})\otimes\pi_{\mathrm{ev}}(b_{k-2j-1}).
\]
These $f_j$ are linearly independent. Applying the coproduct formula from Example \ref{ex:depth12}, we obtain for \(k=2N\)
\begin{equation*}
\delta(e_i)
=f_{N-1-i}
+\sum_{j=0}^{N-1}
\left(\binom{2j}{2i}-\binom{2j}{k-2-2i}\right)f_j.
\end{equation*}
The matrix \(R_k=(r_{j,i})_{0\leq i,j\leq N-1}\) of \(\delta\) is therefore given by
\begin{equation}\label{eq:Rmatrix}
r_{j,i}=\delta_{i+j,N-1}+\binom{2j}{2i}-\binom{2j}{k-2-2i},
\end{equation}
where \(\delta_{i+j,N-1}\) denotes the Kronecker delta.  For \(\boldsymbol a=(a_0,\ldots,a_{N-1})\in\QQ^N\), define
\begin{equation}\label{eq:lewis}
P_{\boldsymbol a}
=\sum_{j=0}^{N-1}a_jX^{2j}Y^{k-2-2j},\qquad
\mathsf L(P_{\boldsymbol a})(X,Y)=P_{\boldsymbol a}(Y,X)+P_{\boldsymbol a}(X+Y,Y)-P_{\boldsymbol a}(X+Y,X).
\end{equation}
The coefficient of  \(X^{2i}Y^{k-2-2i}\) in \(\mathsf L(P_{\boldsymbol a})\) is exactly the \(i\)-th component of \(R_k^T\boldsymbol a\). Therefore, \(R_k^T\boldsymbol a=0\) if and only if \(\mathsf L(P_{\boldsymbol a})\) is an odd polynomial in \(X\) and \(Y\).

We show that in this case \(\mathsf L(P_{\boldsymbol a})\) vanishes completely.  Directly from \cref{eq:lewis} we obtain
\begin{equation}\label{eq:lewis-sym}
 \mathsf L(P_{\boldsymbol a})(X,Y)+\mathsf L(P_{\boldsymbol a})(Y,X)=P_{\boldsymbol a}(X,Y)+P_{\boldsymbol a}(Y,X).
\end{equation}
The left-hand side of \cref{eq:lewis-sym} is odd in \(X\) by assumption and the right-hand side is even in \(X\) by definition of \(P_{\boldsymbol a}\). This means both sides vanish, and we get \(P_{\boldsymbol a}(Y,X)=-P_{\boldsymbol a}(X,Y)\). Together with the evenness of \(P_{\boldsymbol a}\) in both variables and \cref{eq:lewis}, we get 
\[
\mathsf L(P_{\boldsymbol a})(-X-Y,Y)=-\mathsf L(P_{\boldsymbol a})(X,Y),
\]  
which implies $\mathsf L(P_{\boldsymbol a})=0$. This shows that \(R_k^T\boldsymbol{a}=0\) if and only if \(\mathsf L(P_{\boldsymbol a})=0\). As \(P_{\boldsymbol a}\) is even in both variables, we have \(\mathsf L(P_{\boldsymbol a})=0\) if and only if \(P_{\boldsymbol a}\in W_k^-\):  If \(\mathsf L(P_{\boldsymbol a})=0\), then \cref{eq:lewis-sym} gives \(P_{\boldsymbol a}(X,Y)+P_{\boldsymbol a}(Y,X)=0\), which by evenness is the first equation in \cref{eq:period-poly}. Substituting \(X=X-Y\) in \(\mathsf L(P_{\boldsymbol a})=0\) and using the antisymmetry and the evenness, gives the second one. Thus, \(P_{\boldsymbol a}\in W_k^-\). The converse statement follows from reversing these steps.  

In total, we obtain that \(R_k^T\boldsymbol{a}=0\) if and only if \(P_{\boldsymbol a}\in W_k^-\). This means, \(\ker R_k^T\cong W_k^-\). Since \(R_k\) is the matrix of \(\delta\), we deduce
\[
\dim_\QQ\ker\delta =\dim_\QQ\ker R_k =\dim_\QQ\ker R_k^T =\dim_\QQ W_k^-=\dim_\QQ M_k. \qedhere
\]
\end{proof}

Notice that the proof of Theorem \ref{thm:kernelM} identifies \(W_k^-\) with the kernel of \(R_k^T\), while the kernel of \(\delta\) corresponds to the kernel of \(R_k\) itself. We want to make the connection between these two explicit.  For \(P\in W_k^-\), define \(c^P_{r,s}\in\QQ\) for \(r+s=k\) by
\begin{equation}\label{eq:pp-recipe}
P(X+Y,Y)=\sum_{\substack{r+s=k\\ r,s\geq1}}c^P_{r,s}\binom{k-2}{r-1}X^{r-1}Y^{s-1}.
\end{equation}

\begin{prop}\label{prop:period-kernel-map}
The assignment
\[
P\mapsto \sum_{\substack{r+s=k\\ r,s\geq1 \text{ odd}}} c^P_{r,s}b_rb_s
\] 
is an isomorphism from $W_k^-$ to $\ker\delta$.
\end{prop}
\begin{proof}
Put $k=2N$ and $d=k-2$. Let \(P(X,Y)=\sum_{i=0}^{N-1}a_iX^{2i}Y^{d-2i}\in W_k^-\) and $c_i=c^P_{2i+1,k-2i-1}$. Define the matrices
\[
B=\left(\binom{2i}{2j}\right)_{0\leq i,j\leq N-1},\qquad
D=\operatorname{diag}\left(\binom d0,\binom d2,\ldots,\binom dd\right),
\]
then we have for \(\boldsymbol{a}=(a_0,\ldots,a_{N-1})\) and \(\boldsymbol{c}=(c_0,\ldots,c_{N-1})\) by \cref{eq:pp-recipe}
\begin{align} \label{eq:ca}
\boldsymbol{c}=D^{-1}B^T\boldsymbol{a}.
\end{align}
Let \(J=(\delta_{i+j,N-1})_{0\leq i,j\leq N-1}\), then by \cref{eq:Rmatrix} we have 
\begin{align} \label{eq:formula_Rk}
R_k=J+B-BJ.
\end{align}
We deduce
\begin{align} \label{eq:Rk_c}
R_k\boldsymbol{c}=(J+B-BJ)\boldsymbol{c}=D^{-1}JB^T\boldsymbol{a}+BD^{-1}(1-J)B^T\boldsymbol{a},
\end{align}
as the matrices $D$ and $J$ commute. By the proof of Theorem \ref{thm:kernelM}, we have \(R_k^T\boldsymbol{a}=0\), which is by \cref{eq:formula_Rk} equivalent to \(J\boldsymbol{a}+B^T\boldsymbol{a}=JB^T\boldsymbol{a}\). As \(P(Y,X)=-P(X,Y)\) we have \(J\boldsymbol{a}=-\boldsymbol{a}\), and thus \((1-J)B^T\boldsymbol{a}=\boldsymbol{a}\). Hence, \cref{eq:Rk_c} simplifies to
\begin{align} \label{eq:Rk_C_2}
R_k\boldsymbol{c}=D^{-1}JB^T\boldsymbol{a}+BD^{-1}\boldsymbol{a}.
\end{align}
We have the binomial identity
\[
 \binom d{2i}\binom{2i}{2j}
 =\binom d{2j}\binom{d-2j}{d-2i},
\]
which is equivalent to \(DB=JB^TJD\), and hence \(BD^{-1}=D^{-1}JB^TJ\). Therefore, \cref{eq:Rk_C_2} reduces to
\[
 R_k\boldsymbol c
 =D^{-1}JB^T(\boldsymbol a+J\boldsymbol a).
\]
Using again \(J\boldsymbol{a}=-\boldsymbol{a}\), we get \(R_k\boldsymbol{c}=0\), which means
\[
\sum_{\substack{r+s=k\\r,s\geq1\text{ odd}}}c_{r,s}^Pb_rb_s \in \ker \delta.
\]
Both $D$ and $B$ are invertible, so it follows from \cref{eq:ca} that the assignment \(P\mapsto \sum c_{r,s}^P b_rb_s\) is injective. By Theorem \ref{thm:kernelM}, we have \(\dim_\QQ W_k^-=\dim_\QQ M_k=\dim_\QQ \ker \delta\), hence we get an isomorphism. 
\end{proof}
For the Eisenstein polynomial \(P(X,Y)=X^{k-2}-Y^{k-2}\), all coefficients \(c^P_{r,s}\) with \(r\geq2\) are equal to \(1\), and we obtain
\begin{equation}\label{eq:sum-element}
\sum_{\substack{a+b=k\\ a\geq3,\,b\geq1\text{ odd}}}
b_{a}b_{b}\in \ker \delta.
\end{equation}
This can be seen as an analogue of the sum formula for double zeta values.  

The kernel elements corresponding to cusp forms are exactly the relations of \cite{GKZ}.  In weight \(12\), the even period polynomial \(P(X,Y)=X^2Y^2(X^2-Y^2)^3\) satisfies \(P(X+Y,Y)=X^3Y^2(X+Y)^2(X+2Y)^3\), and thus \((c^P_{5,7},c^P_{7,5},c^P_{9,3})=\tfrac{1}{630}(84,75,14)\). We get
\begin{equation}\label{eq:GKZ-element}
84\,b_5b_7+75\,b_7b_5+14\,b_9b_3 \in \ker \delta.
\end{equation}
Up to a factor \(2\), these are the coefficients in the relation 
\[ 168\,\zeta(5,7)+150\,\zeta(7,5)+28\,\zeta(9,3) =\tfrac{5197}{691}\,\zeta(12)
\]
attached to the cusp form of weight \(12\) given in \cite{GKZ}. Moreover, we get the following from the results in \cite{GKZ}.

\begin{prop}\label{prop:pp-relations}
For even \(k\geq4\) and \(P\in W_k^-\), we have
\begin{equation*}
\sum_{\substack{r+s=k\\ r,s\geq1\text{ odd}}}c^P_{r,s}\,\gfh(r,s)=0.
\end{equation*}
\end{prop}

\begin{proof}
For all \(r,s\geq1\), \(r+s=k\), by \cite{BIM}*{Proposition 2.9} we have
\begin{equation}\label{eq:double_shuffle}
\begin{aligned}
\gf(r)\gf(s)&=\gf(r,s)+\gf(s,r)+\gf(k) \\
&=\sum_{\substack{a+b=k\\ a,b\geq1}}
\left[\binom{a-1}{r-1}+\binom{a-1}{s-1}\right]\gf(a,b)
\;+\;\binom{k-2}{r-1}\,\gf(k-1,0).
\end{aligned}
\end{equation}
Moreover, from \cite{BIM}*{Corollary~2.11(i)} we get
\begin{equation*}
\gf(k-1,0)=\frac{k+1}{2}\,\gf(k)-\sum_{\substack{k_1+k_2=k\\ k_1,k_2\geq2\text{ even}}}\gf(k_1)\gf(k_2).
\end{equation*}
Since $k$ is even, all terms on the right vanish in $\fmeshat$, so
\[
\gfh(k-1,0)=0.
\]
Therefore, \cref{eq:double_shuffle} becomes in $\fmeshat$
\begin{equation}\label{eq:double_shuffle_modeven}
\begin{aligned}
\gfh(r)\gfh(s)&=\gfh(r,s)+\gfh(s,r)+\gfh(k) \\
&=\sum_{\substack{a+b=k\\ a,b\geq1}}
\left[\binom{a-1}{r-1}+\binom{a-1}{s-1}\right]\gfh(a,b).
\end{aligned}
\end{equation}
This means, \(\fmeshat\) is a realization of the formal double zeta space \(\mathcal D_k\) from \cite{GKZ} via the map
\[
\Phi:\quad Z_{r,s}\mapsto\gfh(r,s),\qquad P_{r,s}\mapsto\gfh(r)\gfh(s),\qquad Z_k\mapsto\gfh(k).
\]
Let $P\in W_k^-$ and let $c^P_{r,s}$ be the coefficients defined in \cref{eq:pp-recipe}. By \cite{GKZ}*{Theorem~3}, there are rational numbers
$\alpha^P_{r,s}$ ($r,s$ even) and $\beta^P$ such that in $\mathcal D_k$
\begin{equation*}
\sum_{\substack{r+s=k\\ r,s\text{ odd}}}c^P_{r,s}\,Z_{r,s}
=\sum_{\substack{r+s=k\\ r,s\text{ even}}}\alpha^P_{r,s}\,P_{r,s}+\beta^P\,Z_k .
\end{equation*}
Applying $\Phi$ to this relation gives
\[
\sum_{\substack{r+s=k\\ r,s\text{ odd}}}c^P_{r,s}\,\gfh(r,s)
=\sum_{\substack{r+s=k\\ r,s\text{ even}}}\alpha^P_{r,s}\,\gfh(r)\gfh(s)+\beta^P\,\gfh(k)=0 .
\qedhere
\]
\end{proof}
In the dimension conjecture \cref{eq:dimension} the number of relations is counted by the term \(\mathsf D(X)\mathsf W(X)\). We have
\begin{equation*}
\mathsf W(X)
=\sum_{\substack{k\geq4\\k\text{ even}}}
\dim_\QQ M_k\,X^k+\mathsf S(X),
\end{equation*}
i.e.,  the number of relations is counted by modular forms plus cusp forms and derivatives of it. Theorem \ref{thm:kernelM} accounts for the modular forms. The relations counted by cusp forms are not understood so far. For example, we have
\begin{equation}\label{eq:new-relation}
\begin{aligned}
6\,\gfh(2,3,7)-6\,\gfh(2,5,5)+9\,\gfh(2,7,3)
&+6\,\gfh(3,2,7)-6\,\gfh(5,2,5)+9\,\gfh(7,2,3)\\
&=186\,\gfh(3,9)+3\,\gfh(7,5)+184\,\gfh(9,3).
\end{aligned}
\end{equation}
One checks that the corresponding element
\begin{align*}
r_{12}
={}&6\,b_2b_3b_7-6\,b_2b_5b_5+9\,b_2b_7b_3
+6\,b_3b_2b_7-6\,b_5b_2b_5+9\,b_7b_2b_3\\
&-186\,b_3b_9-3\,b_7b_5-184\,b_9b_3
\end{align*}
does not lie in the kernel of \((\pi_{\mathrm{ev}}\otimes\pi_{\mathrm{ev}})\circ\widetilde{\Delta}\), instead
\begin{equation}\label{eq:secondary}
\widetilde\Delta(r_{12})\in (I_{\mathrm{ev}}+I_\tau)\otimes\QB^0+\QB^0\otimes(I_{\mathrm{ev}}+I_{\tau}).
\end{equation}
In particular, for the relations counted by cusp forms the \(\tau\)-invariance encoded in \(I_{\tau}\) seems to play a role.

Finally, the dimension conjecture in \cref{eq:dimension} leads to the following candidate for a spanning set of \(\fmeshat\). Consider the elements
\[
\gfh(2^{m_1},k_1,\ldots,2^{m_r},k_r),\quad m_j\geq0,\ k_j\geq1 \text{ odd}.
\]  
The number of these elements in weight \(k\) is the coefficient of \(X^k\) in \((1-\mathsf D(X)\mathsf O(X))^{-1}\).  Define the numbers \(r_k\geq0\) by
\begin{align}\label{eq:rk}
\sum_{k\geq0}r_kX^k
&=\frac{1}{1-\mathsf D(X)\mathsf O(X)}-\frac{1}{1-\mathsf D(X)\bigl(\mathsf O(X)-\mathsf W(X)\bigr)}
\end{align}

\begin{conj}\label{conj:blockspan}
The elements \(\gfh(2^{m_1},k_1,\ldots,2^{m_r},k_r)\), \(m_j\geq0\), \(k_j\geq1\) odd, span \(\fmeshat\). In each weight \(k\) they satisfy exactly \(r_k\) linearly independent relations.
\end{conj}

Conjecture \ref{conj:blockspan} implies the dimension conjecture \cref{eq:dimension}.  We verified Conjecture \ref{conj:blockspan} for all weights \(k\leq13\) in SageMath, and for \(k=14\) by a calculation modulo two large primes. 

\section{An \(\mathfrak{sl}_2\)-action}\label{sec:sl2}

In this section, we want to equip the Hopf algebra \((\fmeshat,*,\Delta)\) with an \(\mathfrak{sl}_2\)-action. The three Hopf derivations, which we introduce in the following, come from the derivations in \cite{BIM}, \cite{Ba3}.

\subsection{The operator \(D\)}
 
 Consider the map \(D:\QB^0\to \QB^0\) given by
\[
D\bigl(b_{k_1}b_0^{m_1}\cdots b_{k_r}b_0^{m_r}\bigr)
=\sum_{1\leq i\leq j\leq r}k_i(m_j+1)
 b_{k_1}b_0^{m_1}\cdots b_{k_i+1}\cdots
 b_{k_j}b_0^{m_j+1}\cdots b_{k_r}b_0^{m_r},
\]
where both changes are made in the same block when \(i=j\). It is a derivation for \((\QB^0,*)\) by \cite[Proposition 4.9]{BIM}. Moreover, we have
\begin{equation}\label{eq:D-series}
D(\genA)\bi{X_1,\ldots,X_r}{Y_1,\ldots,Y_r}=\sum_{i=1}^r \partial_{X_i}\partial_{Y_i}\genA\bi{X_1,\ldots,X_r}{Y_1,\ldots,Y_r}.
\end{equation}

\begin{lem} \label{lem:D-series_tilde}
We have
\[
D(\widetilde\genA)\bi{X_1,\ldots,X_r}{Y_1,\ldots,Y_r}=\sum_{i=1}^r \partial_{X_i}\partial_{Y_i}\widetilde\genA\bi{X_1,\ldots,X_r}{Y_1,\ldots,Y_r}.
\]
\end{lem}

\begin{proof} 
We argue by induction on \(r\), using the recursion \cref{eq:tilde-recursion} for \(\widetilde\genA_r\).
For any term in
\begin{equation} \label{eq:tildeA-prod}
\sum_{i=1}^r \genA_{[1,i]}^{(0)}\widetilde{\genA}_{[i+1,r]}^{(0)}
\end{equation}
the factors live in pairwise disjoint sets of variables, so each $\partial_{X_i}\partial_{Y_i}$ acts on exactly one factor. So by the induction hypothesis and \cref{eq:D-series}, we deduce that \(\sum\nolimits_{i=1}^r \partial_{X_i}\partial_{Y_i}\) acts as \(D\) on \cref{eq:tildeA-prod}.
Next, consider the remaining terms
\begin{equation} \label{eq:tildeA-poles}
\sum_{i=1}^r \frac{1}{X_i} \Big(\genA_{[1,i-1]}^{(0)}\widetilde{\genA}_{[i+1,r]}^{(0)}-\genA_{[1,i-1]}^{(X_i)}\widetilde{\genA}_{[i+1,r]}^{(X_i)}\Big)=:\sum_{i=1}^r G_i.
\end{equation}	
The variable \(Y_i\) does not occur in \(G_i\), hence \(\partial_{X_i}\partial_{Y_i}G_i=0\). For $\ell\neq i$,
the operator $\partial_{X_\ell}\partial_{Y_\ell}$ does not see the denominator. So, as before we apply the induction hypothesis and \cref{eq:D-series}, and get that \(\sum\nolimits_{i=1}^r \partial_{X_i}\partial_{Y_i}\) acts as \(D\) on \cref{eq:tildeA-poles}.
\end{proof}

\begin{prop}\label{prop:D-coderivation}
The derivation $D$ is a coderivation for $\Delta:\QB^0\to \QB^0\otimes \QB^0$, i.e.
\[
\Delta\circ D=(D\otimes\operatorname{id}+\operatorname{id}\otimes D)\circ\Delta.
\]
\end{prop}

\begin{proof}
We show that for all \(r\geq1\)
\begin{equation} \label{eq:D_coderiv}
(D\otimes\operatorname{id}+\operatorname{id}\otimes D)\Delta(\genA_r)
=\Delta D(\genA_r).
\end{equation}
As \(\Delta\) acts on the coefficients and \(\sum\nolimits_{i=1}^r \partial_{X_i}\partial_{Y_i}\) on the monomials in \(X_i,Y_i\), the right-hand side of \cref{eq:D_coderiv} is equal to \(\sum\nolimits_{i=1}^r \partial_{X_i}\partial_{Y_i}\Delta(\genA_r)\). Hence, we have to show that
\begin{equation}\label{eq:D_coderiv-reformulated}
\sum_{i=1}^r\partial_{X_i}\partial_{Y_i}\Delta(\genA_r)
=(D\otimes\id+\id\otimes D)\Delta(\genA_r).
\end{equation}
By Definition~\ref{def:coproduct}, \(\Delta(\genA_r)\) is a finite sum of terms
\begin{equation}\label{eq:summand-shape}
S_{\boldsymbol n,\boldsymbol r}\bi{X_1,\ldots,X_r}{Y_1,\ldots,Y_r}
=Q^{\genA}_{\boldsymbol n,\boldsymbol r}\bi{X_1,\ldots,X_r}{Y_1,\ldots,Y_r}
\otimes
\genA\bi{X_{n_1},\ldots,X_{n_j}}{Y_{r_0+1:r_1},\ldots,Y_{r_{j-1}+1:r_j}},
\end{equation}
indexed by \(0\leq j\leq r\) and \(0=r_0<n_1\leq r_1<\cdots<n_j\leq r_j\leq r\).
We call \([r_{i-1}+1,r_i]\) the \(i\)-th marked block with marked position \(n_i\), and \([r_j+1,r]\) the trailing block. For the \(i\)-th marked block introduce the variables
\begin{equation}\label{eq:block-coordinates}
x^{(i)}_0=X_{n_i},\quad y^{(i)}_0=Y_{r_{i-1}+1:r_i},\quad
x^{(i)}_\ell=X_\ell-X_{n_i},\quad y^{(i)}_\ell=Y_\ell\quad(r_{i-1}<\ell\leq r_i,\ \ell\neq n_i).
\end{equation}
Then, \(S_{\boldsymbol n,\boldsymbol r}\) is equal to
\[
\left(\prod_{i=1}^j\genA\bi{x^{(i)}_{r_{i-1}+1},\ldots,x^{(i)}_{n_i-1}}{y^{(i)}_{r_{i-1}+1},\ldots,y^{(i)}_{n_i-1}}\widetilde\genA\bi{x^{(i)}_{n_i+1},\ldots,x^{(i)}_{r_i}}{y^{(i)}_{n_i+1},\ldots,y^{(i)}_{r_i}}\right)\genA\bi{X_{r_j+1},\ldots,X_r}{Y_{r_j+1},\ldots,Y_r}\otimes\genA_j\bi{x^{(1)}_0,\ldots,x^{(j)}_0}{y^{(1)}_0,\ldots,y^{(j)}_0}.
\]
We show
\begin{equation}\label{eq:per-term}
\sum_{i=1}^r\partial_{X_i}\partial_{Y_i}S_{\boldsymbol n,\boldsymbol r}
=(D\otimes\id+\id\otimes D)S_{\boldsymbol n,\boldsymbol r}
\end{equation}
then summing over all \(\boldsymbol{n},\boldsymbol{r}\) gives \cref{eq:D_coderiv-reformulated}. From
\cref{eq:block-coordinates}, we get
\[
\partial_{X_{n_i}}=\partial_{x^{(i)}_0}-\sum_{\ell\neq n_i}\partial_{x^{(i)}_\ell},\qquad
\partial_{X_\ell}=\partial_{x^{(i)}_\ell},\qquad
\partial_{Y_{n_i}}=\partial_{y^{(i)}_0},\qquad
\partial_{Y_\ell}=\partial_{y^{(i)}_\ell}+\partial_{y^{(i)}_0}\qquad(\ell\neq n_i).
\]
Hence
\begin{equation}\label{eq:block-laplacian}
\begin{aligned}
\sum_{\ell=r_{i-1}+1}^{r_i} \partial_{X_\ell}\partial_{Y_\ell}
&=\partial_{x^{(i)}_0}\partial_{y^{(i)}_0}
+\sum_{r_{i-1}< \ell<n_i}\partial_{x^{(i)}_\ell}\partial_{y^{(i)}_\ell}
+\sum_{n_i<\ell\leq r_i}\partial_{x^{(i)}_\ell}\partial_{y^{(i)}_\ell},
\end{aligned}
\end{equation}
and thus
\begin{equation}\label{eq:split}
\sum_{i=1}^r\partial_{X_i}\partial_{Y_i}
=\sum_{i=1}^{j}\partial_{x^{(i)}_0}\partial_{y^{(i)}_0}
+\sum_{i=1}^{j}\Big(\sum_{r_{i-1}<\ell<n_i}\partial_{x^{(i)}_\ell}\partial_{y^{(i)}_\ell}
+\sum_{n_i<\ell\leq r_i}\partial_{x^{(i)}_\ell}\partial_{y^{(i)}_\ell}\Big)
+\sum_{r_j<\ell\leq r}\partial_{X_\ell}\partial_{Y_\ell}.
\end{equation}
The variables \(x^{(i)}_0, y^{(i)}_0\) occur in $S_{\boldsymbol n,\boldsymbol r}$
only in the right tensor factor. So, by \cref{eq:D-series} the term \(\sum\nolimits_{i=1}^j \partial_{x^{(i)}_0}\partial_{y^{(i)}_0}\) acts on
\(S_{\boldsymbol n,\boldsymbol r}\) as \(\id\otimes D\).

All other variables \(x^{(i)}_\ell, y^{(i)}_\ell\) and \(X_\ell, Y_\ell\) occur only in the left tensor
factor of \(S_{\boldsymbol n,\boldsymbol r}\). More precisely, each pair \(x^{(i)}_\ell, y^{(i)}_\ell\) occurs in exactly one factor, so \(\partial_{x^{(i)}_\ell}\partial_{y^{(i)}_\ell}\)  gets applied to one factor and leaves all others unchanged, and similarly for the pairs  \(X_\ell, Y_\ell\). So we use again \cref{eq:D-series} and Lemma \ref{lem:D-series_tilde}, and get that 
\begin{equation*}
\sum_{i=1}^{j}\Big(\sum_{r_{i-1}<\ell<n_i}\partial_{x^{(i)}_\ell}\partial_{y^{(i)}_\ell}
+\sum_{n_i<\ell\leq r_i}\partial_{x^{(i)}_\ell}\partial_{y^{(i)}_\ell}\Big)
+\sum_{r_j<\ell\leq r}\partial_{X_\ell}\partial_{Y_\ell}
\end{equation*}
acts on $S_{\boldsymbol n,\boldsymbol r}$ as $D\otimes\operatorname{id}$. Both together proves \cref{eq:per-term}.
\end{proof}

\begin{cor} \label{cor:D_Hopf_deriv}
(i) The map \(D\) induces a Hopf derivation on \((\fmeshat,*, \Delta)\). \\
(ii) The map \(D\) induces a coderivation for \(\rho\), i.e., we have
\[\rho\circ D=(D\otimes\operatorname{id}+\operatorname{id}\otimes D)\circ \rho.
\]
\end{cor}

\begin{proof}
The map \(D\) is a derivation preserving \(I_\tau\) by \cite[Proposition 4.9]{BIM}. Moreover, we have
\[
D(b_kb_0^m)=k(m+1)b_{k+1}b_0^{m+1},
\]
so \(D(I_{\mathrm{ev}})\subseteq I_{\mathrm{ev}}\). Thus \(D\) induces derivations on \(\fmes\) and \(\fmeshat\), and Proposition \ref{prop:D-coderivation} gives both coderivation identities. 
\end{proof}

\subsection{The weight operator \(W\)}

The weight operator \(W:\QB^0\to \QB^0\) is given by
\[
W(b_{k_1}b_0^{m_1}\cdots b_{k_r}b_0^{m_r})=(k_1+m_1+\cdots+k_r+m_r)b_{k_1}b_0^{m_1}\cdots b_{k_r}b_0^{m_r}.
\]
As \((\QB^0,*,\Delta)\) is a weight-graded Hopf algebra, the map \(W\) is a Hopf derivation. Also \(\fmes\) and \(\fmeshat\) are weight-graded, hence we deduce the following.

\begin{prop} \label{prop:W_Hopf_deriv}
(i) The map \(W\) induces a Hopf derivation on \((\fmeshat,*, \Delta)\). \\
(ii) The map \(W\) induces a coderivation for \(\rho\).
\end{prop}

\subsection{The operator \(\delta\)} 

Define the bimould \(E\) by \(E_1\binom{X_1}{Y_1}=-\frac{X_1+Y_1}{2}\), \(E_2\binom{X_1,X_2}{Y_1,Y_2}=\frac{1}{4}\) and \(E_r=0\) for \(r\neq1,2\). Moreover, let \(\delta_0\) be the operator on bimoulds given by
\[
\delta_0=\ganit_{\pic}\circ\ Q\circ\ganit_{\poc},
\]
where \(Q(A_r)=(X_1Y_1+\cdots+X_rY_r)A_r\) for any bimould \(A=(A_r)_{r\geq0}\). Following \cite{Ba3}, we set
\begin{align*}
\delta_{\operatorname{BvI}}&=\delta_0+\preuri(-,E), \\
\overline\delta^\vee&= \delta_0+\uri(-,E),
\end{align*}
where the operators \(\preuri\) and \(\uri\) are defined in \cref{eq:preuri-lambda} and \cref{eq:def_uri}.
By \cite{Ba3}*{Theorem~A}, the operator \(\overline\delta^\vee\) is a derivation of \((\operatorname{BARI}_{\underline{il},swap}^{\operatorname{pol}},\uri)\) of weight \(2\). The operator \(\delta_{\operatorname{BvI}}\) agrees with the bimould operator of \cite{BIM} by \cite{Ba3}*{Proposition 3.2}, so in particular, it also preserves power series bimoulds.

\begin{dfn} Define the operator \(\delta:\QB^0\to\QB^0\) coefficientwise by \(\delta(1)=0\) and for \(r\geq1\) by
\[
\sum_{\substack{k_1,\ldots,k_r\geq1 \\ m_1,\ldots,m_r\geq0}} \delta(b_{k_1}b_0^{m_1}\cdots b_{k_r}b_0^{m_r}) \prod_{i=1}^r X_i^{k_i-1} (Y_1+\cdots+Y_i)^{m_i}=\delta_{\operatorname{BvI}}(\genA)\bi{X_1,\ldots,X_r}{Y_1,\ldots,Y_r}.
\]	
\end{dfn}
The operator \(\delta\) is a derivation on \((\QB^0,*)\) and preserves \(I_\tau\) by \cite[Proposition 4.11]{BIM}, so it induces a derivation on \(\fmes\). Since \(\delta(b_2)=-\tfrac12\), it does not descend to \(\fmeshat\). We construct a corrected operator \(\overline\delta\) on \(\fmeshat\) compatible with the coaction \(\rho\).

For \(A\in\operatorname{BARI}_{\underline{il},swap}^{\operatorname{pol}}\), let \(\ell_A\) be as in Lemma \ref{lem:Lie_iso_BARI_Prim} the primitive functional on \(\fmeshat\) satisfying \(\ell_A(\pi(\genA))=A\). Via the isomorphism in Lemma \ref{lem:Lie_iso_BARI_Prim}, the derivation \(\overline\delta^\vee\) induces a derivation on \(\operatorname{Prim}((\fmeshat)^\vee)\) by \(\overline\delta^\vee(\ell_A)=\ell_{\overline\delta^\vee(A)}\) (as any derivation for \(\uri\) is also a derivation for \(-\uri\), we can ignore the sign in \(A\mapsto -\ell_A\) here).

For any \(u\in(\fmeshat)^\vee\), let \(d_u:=(u\otimes\id)\circ\rho\colon\fmes\to\fmes\). We abbreviate \(d_A:=d_{\ell_A}\) for \(A\in \operatorname{BARI}_{\underline{il},swap}^{\operatorname{pol}}\).

\begin{lem} \label{lem:checkdelta_lie}
For any \(A\in\baripol_{\underline{il},swap}\), we have
\[
d_{\overline\delta^\vee(A)}=d_A\circ\delta-\delta\circ d_A.
\]
\end{lem}

\begin{proof}
Let \(A\in\baripol_{\underline{il},swap}\), then \(\varepsilon+t\ell_A:\fmeshat\to \QQ[t]/(t^2)\) is a character (cf. the proof of Lemma \ref{lem:Lie_iso_BARI_Prim}). With \(p:\QB^0\to\fmes\) the projection from \cref{eq:def_p_q}, the convolution identity \cref{eq:char-conv} gives
\begin{align*}
\guri\big(p(\genA),\one+tA\big)=\guri\big(p(\genA),(\varepsilon+t\ell_A)\pi(\genA)\big)=\big(((\varepsilon+t\ell_A)\circ\pi)\star p\big)(\genA)=(\id+t d_A)(p(\genA)).
\end{align*}
In the first equality we applied \(\ell_A(\pi(\genA))=A\) and \(\varepsilon(\pi(\genA))=\one\), in the last step we used the definition of the convolution product and \(d_A\).
By \cref{eq:guri-infinitesimal}, we also have
\begin{align*}
\guri(p(\genA),\one+tA)=p(\genA)+t\preuri(p(\genA),A),    
\end{align*}
hence we deduce
\begin{equation}\label{eq:infinitesimal}
d_A(p(\genA))=\preuri(p(\genA),A).
\end{equation}
It is straight-forward to see that \(Q\) is a derivation for \(\preari\). Hence, by conjugating by \(\ganit_{\pic}\) and using \cref{eq:preuri_and_preari} we deduce that \(\delta_0\) is a derivation for \(\preuri\). This can be written as 
\begin{equation}\label{eq:delta0-derivation}
[\delta_0,\preuri(-,A)]=\preuri(-,\delta_0(A)).
\end{equation}
Moreover, the associativity of the guri product directly implies that
\begin{equation}\label{eq:right-prelie}
[\preuri(-,E),\preuri(-,A)]=\preuri(-,\uri(A,E)).
\end{equation}
Combining \cref{eq:delta0-derivation} and \cref{eq:right-prelie}, we obtain 
\begin{align}\label{eq:deltaBvI_preuri}
[\delta_{\operatorname{BvI}},\preuri(-,A)]
&=[\delta_0+\preuri(-,E),\preuri(-,A)]=\preuri(-,\delta_0(A)+\uri(A,E)) \\
&=\preuri(-,\overline\delta^\vee(A)). \notag
\end{align}
With \cref{eq:infinitesimal} and \cref{eq:deltaBvI_preuri} we get
\begin{align*}
(d_A\delta-\delta d_A)(p(\genA))
&=\bigl[\delta_{\operatorname{BvI}},\preuri(-,A)\bigr](p(\genA))=\preuri(p(\genA),\overline\delta^\vee(A))
=d_{\overline\delta^\vee(A)}(p(\genA)). 
\end{align*}
Since the coefficients of \(p(\genA)\) span \(\fmes\), this proves the claimed formula.
\end{proof}
The derivation \(\overline\delta^\vee\) on the Lie algebra \(\baripol_{\underline{il},swap}\simeq \operatorname{Prim}((\fmeshat)^\vee)\) uniquely extends to a Hopf derivation on \(U(\operatorname{Prim}((\fmeshat)^\vee))=(\fmeshat)^\vee\). We set
\[
\overline\delta=\bigl(\overline\delta^\vee\bigr)^\vee:\fmeshat\longrightarrow\fmeshat.
\]
Let \(\varepsilon:\fmes\to \QQ\) be the projection to the weight \(0\) part. Put
\[
\eta:=\varepsilon\circ\delta\colon\fmes\longrightarrow\QQ .
\]
Since \(\delta\) lowers the weight by \(2\), the functional \(\eta\) is supported in
weight \(2\). Explicitly, we have by \cite{BIM}*{(4.6)}
\[
\eta(\gf(2))=-\tfrac12,\qquad \eta(\gf(1,1))=\tfrac14.
\]
As before, let \(q:\fmes\to\fmeshat\) be the projection from \cref{eq:def_p_q}.

\begin{prop}\label{prop:overlinedelta}	\begin{enumerate}[(i)]
\item 	The map \(\overline\delta\) is a Hopf derivation of $(\fmeshat,*,\Delta)$ of
weight $-2$.
\item We have
\begin{equation*}
\rho\circ\delta=(\overline\delta\otimes\id+\id\otimes\delta)\circ\rho .
\end{equation*}
\item For all $f\in\fmes$, we have
\begin{equation*}
\overline\delta\big(q(f)\big)=q(\delta(f))-(\id\otimes\eta)\,\rho(f).
\end{equation*}
\end{enumerate}
\end{prop}

\begin{proof} (i) follows from \(\overline{\delta}^\vee\) being a Hopf derivation of \((\fmeshat)^\vee\) of weight \(2\).

The equality in (ii) is equivalent to
\[
(u\otimes\id)\circ\rho\circ\delta=(u\otimes\id)\circ(\overline\delta\otimes\id+\id\otimes\delta)\circ\rho
\qquad\text{for all }u\in(\fmeshat)^\vee .
\]
Using \((u\otimes\id)(\overline\delta\otimes\id)=(u\circ\overline\delta)\otimes\id=\overline\delta^\vee(u)\otimes\id\) and \((u\otimes\id)(\id\otimes\delta)=\delta\circ(u\otimes\id)\), this reads
\begin{equation}\label{eq:dual-form}
d_u\circ\delta=d_{\overline{\delta}^\vee(u)}+ \delta \circ d_u\qquad \text{ for any } u\in(\fmeshat)^\vee.
\end{equation}
For the counit \(u=\varepsilon\) of \(\fmeshat\), both sides equal \(\delta\), since \(d_\varepsilon=\id\) and \(\overline\delta^\vee(\varepsilon)=0\). The case \(u=\ell_A\) is Lemma \ref{lem:checkdelta_lie}. If \cref{eq:dual-form} holds for \(u,v\in(\fmeshat)^\vee\), coassociativity gives \(d_{uv}=d_v\circ d_u\), and hence
\[
d_{\overline\delta^\vee(uv)}=d_v\circ d_{\overline\delta^\vee(u)}+d_{\overline\delta^\vee(v)}\circ d_u
=d_v\circ(d_u\delta-\delta d_u)+(d_v\delta-\delta d_v)\circ d_u
=d_{uv}\circ\delta-\delta\circ d_{uv}.
\]
So as the algebra \((\fmeshat)^\vee\) is generated by its primitive elements and its unit \(\varepsilon\), the equation \cref{eq:dual-form} holds for every \(u\in(\fmeshat)^\vee\).

To get (iii), apply \(\id\otimes\varepsilon\) to the equation in (ii):
\[
q\circ\delta=(\id\otimes\varepsilon)\circ\rho\circ\delta=(\id\otimes\varepsilon)\circ(\overline\delta\otimes\id+\id\otimes\delta)\circ\rho=\overline\delta\circ q+(\id\otimes\eta)\circ \rho. \qedhere
\]
\end{proof}

\begin{remark}\label{rem:corrected-delta}
By Proposition \ref{prop:overlinedelta}\,(iii), the map \(q\circ\delta-(\id\otimes\eta)\circ\rho\) factors through \(q\) and induces \(\overline\delta\). The correction uses only weight two in the second tensor factor. Applying \(\id\otimes\varepsilon\) to the coaction identity in part (ii) determines \(\overline\delta\circ q\), so the surjectivity of \(q\) proves uniqueness of \(\overline\delta\).
\end{remark}

\subsection{The \(\mathfrak{sl}_2\)-action}

\begin{thm}\label{thm:hopf-sl2}
The Hopf derivations \(D,\ W\), and \(\overline\delta\) form an \(\mathfrak{sl}_2\)-action on \(\fmeshat\), i.e.\ they satisfy
\[ [\overline\delta,D]=W, \quad [W,D]=2D, \quad [ W,\overline\delta]=-2\overline\delta.
\]
\end{thm}

\begin{proof} By Corollary \ref{cor:D_Hopf_deriv}, Proposition \ref{prop:W_Hopf_deriv}, and Proposition \ref{prop:overlinedelta}, the three maps \(D,\ W\) and \(\overline\delta\) are Hopf derivations on \((\fmeshat,*,\Delta)\).

The relations \([W,D]=2D\) and \([W,\overline\delta]=-2\overline\delta\) hold since \(W\) is multiplication by the weight and \(D\), \(\overline\delta\) are homogeneous of weight \(2\), \(-2\). For \([\overline\delta,D]=W\) it suffices, as \(q\) is surjective, to show that \([\overline\delta,D]\circ q=W\circ q\). Using \(D\circ q=q\circ D\), Proposition \ref{prop:overlinedelta} (iii) and \([\delta,D]=W\) on \(\fmes\), cf \cite{BIM}*{Theorem 4.12}, we get
\begin{align*}
[\overline\delta,D]\circ q &=\overline\delta\circ q\circ D-D\circ\overline\delta\circ q\\
&=q\circ\delta\circ D-(\id\otimes\eta)\circ\rho\circ D-q\circ D\circ \delta+D\circ(\id\otimes\eta)\circ\rho \\
&=q\circ W-(\id\otimes\eta)\circ\rho\circ D+D\circ(\id\otimes\eta)\circ\rho .
\end{align*}
By Corollary \ref{cor:D_Hopf_deriv} (ii), we have \((\id\otimes\eta)\circ\rho\circ D=D\circ(\id\otimes\eta)\circ\rho+(\id\otimes(\eta\circ D))\circ\rho\). Moreover, using again \cite{BIM}*{Theorem 4.12} we get \(\eta\circ D=\varepsilon\circ\delta\circ D=\varepsilon\circ(W+D\circ\delta)=0\), since \(\varepsilon\) vanishes on the images of \(W\) and \(D\). Hence, we deduce \([\overline\delta,D]\circ q=q\circ W=W\circ q\).
\end{proof}

\appendix

\section{The guri product and swap invariance} \label{sec:appendix}

We show the compatibility of the guri product and the swap invariance. For this, we temporarily enlarge the localization from the beginning of Section \ref{sec:bimoulds_guri} by inverting all non-zero \(\QQ\)-linear forms in the variables \(X_i,Y_i\).

We denote by \(\operatorname{BARI}^{\operatorname{loc}}\) the space of localized bimoulds \(A\) with \(A_0=0\), and by \(\operatorname{BARI}^{\operatorname{loc}}_{\underline{al}/\underline{al}}\) the subspace of alternal bimoulds \(A\) for which \(\swapop(A)\) is alternal and \(A_1\) is even. Similarly, let \(\bgariloc_{\underline{as}/\underline{as}}\) be the set of symmetral bimoulds \(C\in\bgariloc\) for which \(\swapop(C)\) is symmetral and \(C_1\) is even. Both alternality and symmetrality are for example defined in \cite[Section 2.3]{Sc}. We have the exponential map (cf.\ \cite[Proposition~6.7]{Kaw1})
\begin{equation}\label{eq:expari}
\exp_{\ari}\colon\operatorname{BARI}^{\operatorname{loc}}\overset{\sim}{\longrightarrow}\bgariloc,\qquad
\exp_{\ari}(A)=\one+\sum_{n\geq1}\frac1{n!}\,\preari(\underbrace{A,\ldots,A}_{n}),
\end{equation}
where \(\preari(A,\ldots,A)\) is evaluated from left to right. A bimould \(A\) is alternal if and only if \(\exp_{\ari}(A)\) is symmetral, cf. \cite[Proposition~3.17]{Kaw1} or \cite[Theorem~A.7]{Ko}. The following statements go back to Ecalle \cite[Section 2.8, 4.7]{Ec2}. Since we could not find complete proofs in the published literature, we include them here.
\begin{lem} \label{lem:expari-alal} We have
\[
\exp_{\ari}\bigl(\operatorname{BARI}^{\operatorname{loc}}_{\underline{al}/\underline{al}}\bigr)=\bgariloc_{\underline{as}/\underline{as}}.
\]
\end{lem}
\begin{proof}
Let \(A\in\operatorname{BARI}^{\operatorname{loc}}_{\underline{al}/\underline{al}}\). Then also \(\swapop(A)\in\operatorname{BARI}^{\operatorname{loc}}_{\underline{al}/\underline{al}}\), so \(\swapop(A)\) is push-invariant by \cite[Lemma~2.5.5]{Sc}. Hence \cite[(2.4.10)]{Sc} gives 
\begin{align} \label{eq:swap_preari}
\swapop(\preari(M,A))=\preari(\swapop(M),\swapop(A))
\end{align} for every bimould \(M\), and inductively
\[
\swapop(\exp_{\ari}(A))=\exp_{\ari}(\swapop(A)).
\]
Both sides are symmetral since \(A\) and \(\swapop(A)\) are alternal, and \(\exp_{\ari}(A)_1=A_1\) is even. This shows the inclusion from the left to the right. Conversely, let \(D\in\bgariloc_{\underline{as}/\underline{as}}\) and \(A=\exp_{\ari}^{-1}(D)\). Then, \(A\) is alternal by the above observations. Denote by \(A^{(<n)}\) the bimould with the same components as \(A\) in depths \(<n\) and zero otherwise. We show \(A^{(<n)}\in\operatorname{BARI}^{\operatorname{loc}}_{\underline{al}/\underline{al}}\) by induction on \(n\); for \(n=2\) this holds as \(A_1=D_1\) is even. By the first part, \(D'=\exp_{\ari}(A^{(<n)})\) lies in \(\bgariloc_{\underline{as}/\underline{as}}\). By \cref{eq:expari}, \(D\) and \(D'\) agree in depths \(<n\) and \(D_n-D'_n=A_n\). As both \(\swapop(D)\) and \(\swapop(D')\) are symmetral, we deduce that \(\swapop(D_n-D_n')=\swapop(A_n)\) is alternal. Hence \(A^{(<n+1)}\in\operatorname{BARI}^{\operatorname{loc}}_{\underline{al}/\underline{al}}\), and thus also \(A\in\operatorname{BARI}^{\operatorname{loc}}_{\underline{al}/\underline{al}}\).
\end{proof}

\begin{prop}\label{prop:asas_group}
The pair \((\bgariloc_{\underline{as}/\underline{as}},\gari)\) is a group. Moreover, for all \(C\in\bgariloc\) and \(D\in\bgariloc_{\underline{as}/\underline{as}}\) we have
\begin{equation}\label{eq:swap-gari-bisymmetral}
\swapop(\gari(C,D))=\gari(\swapop(C),\swapop(D)).
\end{equation}
\end{prop}

\begin{proof}
Let \(D\in\bgariloc_{\underline{as}/\underline{as}}\). By Lemma \ref{lem:expari-alal}, we have \(D=\exp_{\ari}(A)\) with \(A\in\operatorname{BARI}^{\operatorname{loc}}_{\underline{al}/\underline{al}}\), and hence for every \(C\in\bgariloc\) (see the proof of \cite[Proposition~6.7]{Kaw1})
\[
\gari(C,D)=\sum_{n\geq0}\frac1{n!}\,\preari(C,\underbrace{A,\ldots,A}_{n}).
\]
From \cref{eq:swap_preari}, we deduce
\[
\swapop(\gari(C,D))=\sum_{n\geq0}\frac1{n!}\,\preari(\swapop(C),\underbrace{\swapop(A),\ldots,\swapop(A)}_{n})=\gari(\swapop(C),\swapop(D)),
\]
proving \cref{eq:swap-gari-bisymmetral}. Symmetral bimoulds form a subgroup of \((\bgariloc,\gari)\) by \cite[Proposition~3.17]{Kaw1}. Hence, for any \(C,D\in\bgariloc_{\underline{as}/\underline{as}}\) both \(\gari(C,D)\) and \(\swapop(\gari(C,D))=\gari(\swapop(C),\swapop(D))\) are symmetral, and \(\gari(C,D)_1=C_1+D_1\) is even. This shows that \(\gari(C,D)\in\bgariloc_{\underline{as}/\underline{as}}\).
\end{proof}

The flexion unit $E\bi{X_1}{Y_1}=1/X_1+1/Y_1$ from \cite{Ec2}*{(3.16)} gives the bimould
\begin{equation}\label{eq:product-bimould-P}
 \cP_r\bi{X_1,\ldots,X_r}{Y_1,\ldots,Y_r}
 =\prod_{i=1}^r\left(\frac1{Y_i}+\frac1{X_i}\right),
 \qquad \cP_0=1.
\end{equation}
A normalized localized bimould \(C\) is called \emph{\(E\)-symmetral} if \(\ganit_{\cP}^{-1}(C)\) is symmetral.

\begin{lem}\label{lem:swap-ganit}
Put \((\picy)_0=1\) and
\[
 (\picy)_r(w_1,\ldots,w_r)
 =\frac1{Y_1\cdots Y_r}
 \qquad(r\geq1).
\]
Then
\begin{equation}\label{eq:P-factorization}
 \ganit_{\cP}=\ganit_{\picy}\circ \ganit_{\pic},
 \qquad
 \ganit_{\poc}\circ\swapop\circ \ganit_{\pic}
 =\ganit_{\cP}^{-1}\circ\swapop.
\end{equation}
\end{lem}

\begin{proof}
By \cref{eq:gaxit-comp}, we have
\begin{align*}
\ganit_{\picy}\circ \ganit_{\pic}=\ganit_F, \qquad  F=\muop\bigl(\picy,\ganit_{\picy}(\pic)\bigr).
\end{align*}
Calculating \(F\) explicitly gives
\[
 F_r
 =\sum_{S\subseteq\{1,\ldots,r\}}
   \prod_{i\in S}\frac1{X_i}
   \prod_{i\notin S}\frac1{Y_i}
 =\prod_{i=1}^r\left(\frac1{X_i}+\frac1{Y_i}\right)
 =\cP_r.
\]
This proves the first identity in \cref{eq:P-factorization}. 
For a normalized bimould \(C\), let
\[
\asna(C)=\antiop\bigl(\swapop(\negop(\antiop(C)))\bigr),
\]
where \(\antiop(C)(w_1,\ldots,w_r)=C(w_r,\ldots,w_1)\) and \(\negop(C)(w_1,\ldots,w_r)=C(-w_1,\ldots,-w_r)\). We have by \cite[Proposition C.2]{BKS}
\begin{equation}\label{eq:swap-ganit-general}
 \swapop\circ\ganit_C
 =\ganit_{\asna(C)}\circ\swapop.
\end{equation}

Applying \cref{eq:swap-ganit-general} to \(C=\poc\) gives
\(\swapop\circ \ganit_{\poc}= \ganit_{\picy}\circ \swapop\), as \(\asna(\poc)=\picy\). This is equivalent to
\[ \ganit_{\picy}^{-1}\circ\swapop=\swapop\circ \ganit_{\pic}.
\]
Applying \(\ganit_{\poc}=\ganit_{\pic}^{-1}\) from the left and using the first identity proves the second.
\end{proof}

Using Lemma \ref{lem:swap-ganit}, we define
\begin{equation}\label{eq:sigma-E}
 \sigma_E
 :=\ganit_{\poc}\circ\swapop\circ \ganit_{\pic} =\ganit_{\cP}^{-1}\circ\swapop.
\end{equation}
In particular, \(\sigma_E^2=\operatorname{id}\).  If \(Q=\ganit_{\poc}(A)\), then
\begin{equation}\label{eq:swap-fixed-point}
 \swapop(A)=A
 \quad\Longleftrightarrow\quad
 \sigma_E(Q)=Q
 \quad\Longleftrightarrow\quad
 \swapop(Q)=\ganit_{\cP}(Q).
\end{equation}

Let \(\bgariloc_{\underline{as}/\underline{Es}}\) be the set of symmetral bimoulds \(C\in \bgariloc\) for which \(\swapop(C)\) is \(E\)-symmetral and \(C\bi{X_1}{Y_1}\) is even.

\begin{prop}\label{prop:group-dimorphic-transport}
\begin{enumerate}[(i)]
\item The pair \((\bgariloc_{\underline{as}/\underline{Es}},\gari)\) is a group.
\item The map $\sigma_E$ restricts to the set \(\bgariloc_{\underline{as}/\underline{Es}}\).
\item For every bimould \(Q\in\bgariloc\) and every \(K\in\bgariloc_{\underline{as}/\underline{Es}}\), we have
\begin{equation}\label{eq:sigma-E-right-equivariance}
 \sigma_E\bigl(\gari(Q,K)\bigr)
 =\gari\bigl(\sigma_E(Q),\sigma_E(K)\bigr).
\end{equation}
\end{enumerate}
\end{prop}

\begin{proof}
Let \(\ess\) be the secondary bimould associated with \(E\) in \cite[Definitions~6.11 and~7.1]{Kaw1}, and put \(\dess=\swapop(\ess)\). By \cite[Theorem~1.4]{Kaw2}, both bimoulds are symmetral. Apply \cite[Corollary 2.8.6]{Sc} to any bimould $A\in \bgariloc$ and $\dess$ (with \(\crash(\dess)=\cP\), cf. \cite[Proposition~7.5]{Kaw1}) to obtain
\[
\swapop\bigl(\gari(\swapop(A),\invgari(\swapop(\dess)))\bigr)=\ganit_{\cP}\bigl(\gari(A,\invgari(\dess))\bigr).
\]
With \(C=\swapop(A)\) and the definition of \(\sigma_E\) this can be rewritten as
\begin{equation}\label{eq:sigma-E-translation}
\sigma_E(\gari(C,\invgari(\ess)))=\gari(\swapop(C),\invgari(\dess)).
\end{equation}
Abbreviate \(\adgari(S)(D)=\gari(S,D,\invgari(S))\). We show that
\begin{equation}\label{eq:group-dimorphic-transport}
\adgari(\ess)(\bgariloc_{\underline{as}/\underline{as}})=\bgariloc_{\underline{as}/\underline{Es}},
\end{equation}
then Proposition \ref{prop:asas_group} implies that \(\bgariloc_{\underline{as}/\underline{Es}}\) is also a group.
For \(D\in\bgariloc_{\underline{as}/\underline{as}}\), \cref{eq:sigma-E-translation} and \cref{eq:swap-gari-bisymmetral} give
\[
\sigma_E(\adgari(\ess)(D))=\adgari(\dess)(\swapop(D)).
\]
As \(\adgari(\dess)(\swapop(D))\) is symmetral and using Proposition \ref{prop:asas_group}, this proves the inclusion from left to right in \cref{eq:group-dimorphic-transport}.

For the converse, first observe that for $C\in \bgariloc$ and any bimould $M$, we have
\begin{equation}\label{eq:ganit-triangular}
\ganit_C(M)_r=M_r+(\text{terms involving only }M_1,\ldots,M_{r-1}).
\end{equation}
Similarly, if $X=\one+X^{(r)}+(\text{depth}>r)$ where $X^{(r)}$ is a bimould concentrated in depth $r$, then
\begin{equation}\label{eq:gari-unipotent}
\adgari(\ess)(X)=\one+X^{(r)}+(\text{depth}>r).
\end{equation}

Now let $K\in\bgariloc_{\underline{as}/\underline{Es}}$ and suppose there is an $A\in \adgari(\ess)(\bgariloc_{\underline{as}/\underline{as}})$ which agrees with $K$ in all depths $<r$ (which clearly exists for $r=1$). 
Then by Proposition \ref{prop:asas_group}, the bimoulds \(K\) and \(A\) are symmetral and all components of depth \(<r\) in \(K-A\) vanish. This implies that the bimould \((K-A)^{(r)}\) whose only non-trivial component is in depth \(r\) and is given by \((K-A)_r\), must be alternal.
By \cref{eq:ganit-triangular} and since $\swapop$ preserves depth, $\sigma_E(K)$ and $\sigma_E(A)$ agree in depths $<r$ and differ by $\swapop((K-A)_r)$ in depth $r$. As $K\in \bgariloc_{\underline{as}/\underline{Es}}$ and also $A\in \bgariloc_{\underline{as}/\underline{Es}}$ by the inclusion shown above, also $\sigma_E(K)$ and $\sigma_E(A)$ are symmetral, and hence as before $\swapop((K-A)^{(r)})$ is alternal. Finally, $(K-A)^{(r)}_1$ is even (it equals $K_1-A_1$ for $r=1$ and
$0$ otherwise). Altogether, we have $(K-A)^{(r)}\in \operatorname{BARI}^{\operatorname{loc}}_{\underline{al}/\underline{al}}$ and hence Lemma \ref{lem:expari-alal} gives
\[
\exp_{\ari}((K-A)^{(r)})\in\bgariloc_{\underline{as}/\underline{as}}.
\]
Moreover, we have $\exp_{\ari}((K-A)^{(r)})=\one+(K-A)^{(r)}+(\text{depth}>r)$ by definition of $\exp_{\ari}$. By
\cref{eq:gari-unipotent}, we deduce
\[
\gari\bigl(A,\adgari(\ess)(\exp_{\ari}((K-A)^{(r)}))\bigr)
=A+(K-A)^{(r)}+(\text{depth}>r),
\]
which is an element of $\adgari(\ess)(\bgariloc_{\underline{as}/\underline{as}})$ which agrees with $K$ in all depths $\leq r$. 
Iterating this process, we obtain for every $r\geq1$ an element of
$\adgari(\ess)(\bgariloc_{\underline{as}/\underline{as}})$ agreeing with $K$ in all
depths $\leq r$. This implies that \(K\) lies in \(\adgari(\ess)(\bgariloc_{\underline{as}/\underline{as}})\), as each symmetrality condition only involves finitely many depths. Thus, also the inclusion from right to left in \cref{eq:group-dimorphic-transport} is proven.

For (ii), let \(K\in\bgariloc_{\underline{as}/\underline{Es}}\). By definition, \(\sigma_E(K)=\ganit_{\cP}^{-1}(\swapop(K))\) is symmetral. Since \(\sigma_E^2=\id\), we also have
\[
\ganit_{\cP}^{-1}(\swapop(\sigma_E(K)))=K,
\]
so \(\swapop(\sigma_E(K))\) is \(E\)-symmetral. This shows \(\sigma_E(K)\in \bgariloc_{\underline{as}/\underline{Es}}\).

For (iii), let \(Q\in \bgariloc\) and \(K\in \bgariloc_{\underline{as}/\underline{Es}}\), and use \cref{eq:group-dimorphic-transport} to write
\[
Q=\gari(C,\invgari(\ess)),\qquad K=\gari(\ess,D,\invgari(\ess)),
\]
with \(C\in\bgariloc\) and \(D\in\bgariloc_{\underline{as}/\underline{as}}\).
Then, with \cref{eq:sigma-E-translation} and \cref{eq:swap-gari-bisymmetral} we compute
\begin{align*}
\sigma_E(\gari(Q,K))&=\sigma_E(\gari(C,D,\invgari(\ess)))\\
&=\gari(\swapop(\gari(C,D)),\invgari(\dess))\\
&=\gari(\swapop(C),\swapop(D),\invgari(\dess))\\
&=\gari(\gari(\swapop(C),\invgari(\dess)),\,\adgari(\dess)(\swapop(D))),
\end{align*}
where the last step is just inserting $\one=\gari(\invgari(\dess),\dess)$.
By \cref{eq:sigma-E-translation}, the first factor equals
$\sigma_E(\gari(C,\invgari(\ess)))=\sigma_E(Q)$. For the second factor, we get with \cref{eq:swap-gari-bisymmetral} and
\cref{eq:sigma-E-translation}
\begin{align*}
\adgari(\dess)(\swapop(D))
&=\gari\bigl(\swapop(\gari(\ess,D)),\invgari(\dess)\bigr) \\
&=\sigma_E\bigl(\gari(\ess,D,\invgari(\ess))\bigr) \\
&=\sigma_E(K).
\end{align*}
Both together give $\sigma_E(\gari(Q,K))=\gari(\sigma_E(Q),\sigma_E(K))$.
\end{proof}

\begin{cor} \label{cor:guri-swap-invariant}
Let $A\in\bgari$ be symmetril and swap invariant and $B\in \bgari_{\underline{is},swap}$, then we have
\[
\swapop(\guri(A,B))=\guri(A,B).
\]
\end{cor}

\begin{proof}
The bimoulds \(\ganit_{\poc}(A)\) and \(\ganit_{\poc}(B)\) are symmetral by \cite{Ko}*{Theorem~3.24} and fixed by \(\sigma_E\) by \cref{eq:swap-fixed-point}. Moreover, \(B\) has even depth one, so \(\ganit_{\poc}(B)\) belongs to \(\bgariloc_{\underline{as}/\underline{Es}}\). Thus \cref{eq:sigma-E-right-equivariance} gives
\[
\sigma_E\bigl(\gari(\ganit_{\poc}(A),\ganit_{\poc}(B))\bigr)=\gari(\ganit_{\poc}(A),\ganit_{\poc}(B)).
\]
Applying $\ganit_{\pic}$ gives by definition of $\sigma_E$ that $\swapop(\guri(A,B))=\guri(A,B)$.
\end{proof}

\begin{lem} \label{lem:guri_inverse}
Let $A\in \bgariloc_{\underline{is},swap}$. Then its inverse with respect to the guri product is
\[
\ganit_{\pic}(\invgari(\ganit_{\poc}(A))) \in \bgariloc_{\underline{is},swap}.
\]
\end{lem}

\begin{proof}
By definition of the guri product, the bimould \(\ganit_{\pic}(\invgari(\ganit_{\poc}(A)))\) is the guri inverse of \(A\). Let \(A\in \bgariloc_{\underline{is},swap}\) and put \(V=\invgari(\ganit_{\poc}(A))\). Then as before, we have \(\ganit_{\poc}(A)\in\bgariloc_{\underline{as}/\underline{Es}}\), and hence the bimould \(V\) is symmetral by \cite{Kaw1}*{Proposition~3.17}. Moreover, \cref{eq:sigma-E-right-equivariance} gives
\[
\one=\sigma_E(\gari(V,\ganit_{\poc}(A)))=\gari(\sigma_E(V),\ganit_{\poc}(A)).
\]
Uniqueness of the gari inverse implies \(\sigma_E(V)=V\). Therefore, 
\[
\ganit_{\pic}(V)=\ganit_{\pic}(\invgari(\ganit_{\poc}(A)))
\]
lies in \(\bgariloc_{\underline{is},swap}\).
\end{proof}

\end{document}